\documentclass[11pt]{amsart}
\usepackage[margin=1.15in]{geometry}
\usepackage{amsmath,amssymb,amsthm,mathtools}
\usepackage{booktabs}
\usepackage{enumitem}
\usepackage{tikz}
\usepackage[colorlinks=true,linkcolor=blue!50!black,citecolor=blue!50!black,urlcolor=blue!50!black]{hyperref}
\usepackage[capitalize,nameinlink]{cleveref}

\newtheorem{theorem}{Theorem}[section]
\newtheorem{lemma}[theorem]{Lemma}
\newtheorem{proposition}[theorem]{Proposition}
\newtheorem{corollary}[theorem]{Corollary}
\newtheorem{conjecture}[theorem]{Conjecture}
\theoremstyle{definition}
\newtheorem{definition}[theorem]{Definition}
\newtheorem{remark}[theorem]{Remark}
\newtheorem{example}[theorem]{Example}
\newtheorem{problem}[theorem]{Problem}

\crefname{theorem}{Theorem}{Theorems}
\crefname{lemma}{Lemma}{Lemmas}
\crefname{proposition}{Proposition}{Propositions}
\crefname{corollary}{Corollary}{Corollaries}
\crefname{conjecture}{Conjecture}{Conjectures}
\crefname{definition}{Definition}{Definitions}
\crefname{remark}{Remark}{Remarks}
\crefname{example}{Example}{Examples}
\crefname{problem}{Problem}{Problems}
\crefname{table}{Table}{Tables}
\crefname{figure}{Figure}{Figures}
\crefname{section}{Section}{Sections}
\crefname{subsection}{Section}{Sections}
\crefname{appendix}{Appendix}{Appendices}
\crefname{equation}{}{}
\crefname{enumi}{}{}

\newcommand{\Z}{\mathbb{Z}}
\newcommand{\Q}{\mathbb{Q}}
\newcommand{\R}{\mathbb{R}}
\newcommand{\F}{\mathbb{F}}
\newcommand{\K}{\mathbb{K}}
\newcommand{\cS}{\mathcal{S}}
\newcommand{\cF}{\mathcal{F}}
\newcommand{\cG}{\mathcal{G}}
\newcommand{\eps}{\varepsilon}
\newcommand{\ex}{\mathrm{ex}}
\newcommand{\Tr}{\mathrm{Tr}}

\title[Extremal bounds for the Gowers--Long problem]{Extremal Bounds for the Gowers--Long Problem through Norm Graphs}

\author{Vihaan Vajpeyi}


\begin{document}

\begin{abstract}
A $3$-graph is $(u,u-4)$-free if no $u-4$ edges span at most $u$ vertices. Gowers and Long conjectured that such graphs have $O(n^{2-\eps_u})$ edges, and described $u=9,10$ as out of reach. We construct tripartite linear $(9,5)$-free $3$-graphs with $\Omega(n^{5/3})$ edges, and $(10,6)$- and $(11,7)$-free ones with $n^{7/4-o(1)}$ edges, beating the deletion bound in all three cases. The constructions are arithmetic triple systems built from the norm graph of $\F_{q^2}/\F_q$ and a cubic twist of it. As a consequence, a conjecture of F\"uredi and Ruszink\'o holds in a strong form, with exponent $3/4$ for sets avoiding $\{x\pm a,x\pm b,x\pm(a+b)\}$. Conversely, the reduction to additive patterns is exact, and over $\F_p^n$ the Gowers--Long conjecture holds for arithmetic triple systems for every $u$. We also give exact quadratic-form criteria for which linear patterns norm graphs and Behrend-type spheres avoid, and show that the exponents $5/3$ and $7/4$ are tied to the wicket and the $3\times3$ grid.
\end{abstract}

\maketitle

\section{Introduction}\label{sec:intro}

A $3$-graph is \emph{linear} if two edges share at most one vertex, and \emph{tripartite} if its vertices split into three classes with every edge meeting each class once. Following Gowers and Long~\cite[Definition~4.7]{GL}, a $3$-graph is \emph{$(u,v)$-free} if no $v$ edges are spanned by at most $u$ vertices.

Brown, Erd\H{o}s and S\'os~\cite{BES} asked for the largest number of edges in a $(u,u-3)$-free $3$-graph. Ruzsa and Szemer\'edi~\cite{RS} solved the first case $(6,3)$: there are $o(n^2)$ edges, and Behrend's construction~\cite{Behrend} shows that $n^{2-o(1)}$ is possible. Gowers and Long, motivated by a problem of Loh on increasing sequences of triples, asked whether forbidding the denser configurations $(u,u-4)$ forces a \emph{power} saving.

\begin{conjecture}[Gowers--Long {\cite[Conjecture~4.11]{GL}}]\label{conj:GL}
For every $u$ there is $\eps_u>0$ such that every $(u,u-4)$-free $3$-graph on $n$ vertices has $O(n^{2-\eps_u})$ edges.
\end{conjecture}

The case $(8,4)$ already has a power bound, since four edges forming a loose $4$-cycle span eight vertices and $\ex_L(n,C_4)=O(n^{3/2})$~\cite{EGM}. Gowers and Long note that ``$(9,5)$ and $(10,6)$ are still out of reach''~\cite[Section~4]{GL}. Write $\ex_u(n)$ for the largest number of edges in a \emph{tripartite linear} $(u,u-4)$-free $3$-graph on $n$ vertices; lower bounds for $\ex_u(n)$ are lower bounds for the conjecture. By \cref{lem:pendant} below, $\ex_9(n)\le\ex_{10}(n)\le\ex_{11}(n)$.

\subsection*{Known bounds}
The deletion argument of Brown, Erd\H{o}s and S\'os~\cite{BES} gives the following baseline.

\begin{proposition}\label{prop:random}
For every $u\ge9$ there is $c_u>0$ with $\ex_u(n)\ge c_u\,n^{2-2/(u-5)}$.
\end{proposition}

\begin{proof}
Take a random tripartite $3$-graph with parts of size $\lfloor n/3\rfloor$ and edge probability $p=\delta n^{-(u-3)/(u-5)}$.
\begin{itemize}
\item The expected number of sets of $u-4$ edges spanning at most $u$ vertices is $O(n^up^{u-4})=O(\delta^{u-4}n^{(2u-12)/(u-5)})$.
\item The expected number of pairs of edges sharing two vertices is $O(n^4p^2)=o(pn^3)$.
\end{itemize}
Since $pn^3=\delta n^{(2u-12)/(u-5)}$, for small $\delta$ we can delete one edge from each bad set and each bad pair and keep $\Omega(pn^3)$ edges. Finally, $(2u-12)/(u-5)=2-2/(u-5)$.
\end{proof}

The deletion exponents are $1.5$, $1.6$, $1.667$ and $1.714$ for $u=9,10,11,12$. Shangguan and Tamo~\cite{ST} improved such bounds by a factor $(\log n)^{1/(e-1)}$ when $\gcd(e-1,3e-v)=1$; for $(10,6)$ this gives $\Omega(n^{8/5}(\log n)^{1/5})$.

For $u=9$, F\"uhrer and Solymosi~\cite{FS} obtained $n^{1.544}$ from cap sets. Large sets avoiding Ruzsa's equation $x+3y=2z+2w$, due to Hametner and Solymosi~\cite{HS}, give $n^{1.5608}$ via an observation of Gowers and Long~\cite[Proposition~4.14]{GL} (see \cref{rem:ruzsa}).

F\"uredi and Ruszink\'o~\cite{FR} constructed linear $3$-graphs with no triangle and no $3\times3$ grid with $n^{1.6-o(1)}$ edges. Their construction is an arithmetic triple system modulo a prime. The closure lemma below (\cref{lem:closure}) holds verbatim modulo a prime, so their graphs are $(10,6)$-free, but they do not beat the deletion exponent.

\subsection*{Main results}

\begin{theorem}\label{thm:nine}
$\ex_9(n)=\Omega(n^{5/3})$. Moreover, the linear Tur\'an number of the wicket satisfies $\ex_L(n,W)=\Omega(n^{5/3})$, and any admissible $\eps_9$ in \cref{conj:GL} satisfies $\eps_9\le1/3$.
\end{theorem}

\begin{theorem}\label{thm:ten}
$\ex_{10}(n)\ge\ex_9(n)$, and
\[
  \ex_{10}(n),\ \ex_{11}(n)\ \ge\ n^{7/4}\exp\big(-O(\sqrt{\log n})\big).
\]
In particular, any admissible $\eps_{10}$ or $\eps_{11}$ in \cref{conj:GL} is at most $1/4$.
\end{theorem}

For all three values of $u$ these beat the deletion bound by a power of $n$: by $n^{1/6}$, $n^{3/20-o(1)}$ and $n^{1/12-o(1)}$ respectively. \Cref{tab:compare} summarises.

\begin{table}[ht]
\centering
\small
\begin{tabular}{@{}cccc@{}}
\toprule
$u$ & deletion $2-\tfrac{2}{u-5}$ & previous best & this paper\\
\midrule
$9$ & $1.5$ & $1.5608$ \cite{HS,GL} & $\mathbf{5/3}$\\
$10$ & $1.6$ & $1.6$ (with a $(\log n)^{1/5}$ factor~\cite{ST}$^{*}$) & $\mathbf{7/4}$\\
$11$ & $1.667$ & $1.667$ & $\mathbf{7/4}$\\
$12$ & $1.714$ & $1.714$ & ---\\
\bottomrule
\end{tabular}
\caption{Exponents $\theta$ of lower bounds $\ex_u(n)\ge n^{\theta-o(1)}$. ${}^{*}$For general $3$-graphs; the construction of~\cite{ST} need not be linear.}
\label{tab:compare}
\end{table}

F\"uredi and Ruszink\'o call a set of integers \emph{$A_6$-free} if it contains no $\{x-a-b,x-b,x-a,x+a,x+b,x+a+b\}$ with $a,b>0$ and $a\ne b$. They call it \emph{$A_4$-free} if it contains no $\{x-2a,x-a,x+a,x+2a\}$ with $a>0$. Let $r(n,\cdot)$ denote the largest size of a subset of $[n]$ avoiding the listed patterns. They proved $r(n,A_6,A_4,AP_3)\ge n^{3/5-o(1)}$ by random deletion and conjectured that $r(n,A_6)\ge n^{3/5+\eps}$ for some $\eps>0$~\cite[Conjecture~2.4]{FR}.

\begin{corollary}\label{cor:FR}
$r(n,A_6,A_4,AP_3)\ge n^{3/4}\exp(-O(\sqrt{\log n}))$. Hence \cite[Conjecture~2.4]{FR} holds for every fixed $\eps<3/20$. Moreover, there are linear $3$-graphs on $n$ vertices with no triangle and no $3\times3$ grid with $n^{7/4}\exp(-O(\sqrt{\log n}))$ edges.
\end{corollary}

\subsection*{Consequence for Loh's problem}
Gowers and Long were led to \cref{conj:GL} by a problem of Loh~\cite{GL}. Let $F(n)$ be the largest length of a sequence of triples in $[n]^3$ in which, for any two terms, the later one is larger in at least two coordinates. It is known that $F(n)\ge n^{3/2}$ when $n$ is a perfect square and $F(n)\le n^{2-\eps}$~\cite{GL}, and Gowers and Long conjectured that $F(n)\le n^{3/2}$~\cite[Conjecture~1.8]{GL}. Their Proposition~4.10 shows that such a sequence, viewed as a tripartite $3$-graph, is $(9,5)$-free. A related family, the $2$-comparable sets, gives $(10,6)$-free graphs, so power bounds for these graphs would bound $F(n)$.

\begin{corollary}\label{cor:loh}
No upper bound for $F(n)$ that uses only the $(9,5)$-freeness of the associated $3$-graph can be smaller than $n^{5/3}$. For $2$-comparable sets, no bound that uses only $(10,6)$-freeness can be smaller than $n^{7/4-o(1)}$. In particular, the conjecture $F(n)\le n^{3/2}$ cannot be proved through the $(9,5)$-relaxation.
\end{corollary}

\begin{proof}
The graphs of \cref{thm:nine,thm:ten} are tripartite with parts of size $O(N)$, and have $\Omega(N^{5/3})$, respectively $N^{7/4-o(1)}$, edges.
\end{proof}

\subsection*{The two constructions}
Let $q$ be an odd prime power, $\K=\F_{q^2}$, and $N(x)=x^{q+1}$ the norm from $\K$ to $\F_q$. Identify $\K\times\F_q$ with $\F_q^3$ and $\K\times\F_q\times\F_q$ with $\F_q^4$ as additive groups.

\begin{theorem}[Norm graph]\label{thm:normgraph}
Let $q\equiv1\pmod3$. The set $V_q=\{(x,N(x)):x\in\K\}\subseteq\F_q^3$, of size $q^2$, contains no pentagon $c\pm d_0$, $c\pm d_1$, $c+d_0+d_1$ with $(d_0,d_1)\ne(0,0)$. In particular it contains no hexagon and no $3$-term progression. If $q\equiv2\pmod 3$, then $V_q$ contains a hexagon.
\end{theorem}

\begin{theorem}[Twisted norm graph]\label{thm:twisted}
Let $q\equiv1\pmod3$, and let $B\subseteq\F_q$ contain no $3$-term progression. The set
\[
  A(q,B)=\{(x,\,b,\,N(x)+b^3):x\in\K,\ b\in B\}\subseteq\F_q^4,
\]
of size $q^2|B|$, contains no hexagon.
\end{theorem}

The algebraic heart of both is that the norm form has no equilateral triangles: $N(u)=N(v)=N(u+v)$ forces $u=v=0$ exactly when $q\equiv1\pmod 3$ (\cref{lem:equilateral}). In \cref{thm:twisted}, if the $b$-coordinates of a hexagon have differences $e_0,e_1,e_2$, the cube $b^3$ produces the quantity $6e_0e_1e_2$, which the norm part cannot cancel. It is non-zero unless the $b$-coordinates form a progression or are constant.

As $q\to\infty$ with $B$ chosen by Behrend's construction, the exponent $\log|A(q,B)|/\log(q^4)$ of $A(q,B)$ in $\F_q^4$ tends to $3/4$. That is above the threshold $2/3$, which \cref{prop:CW} shows is the limit for graphs of polynomial maps of degree at most $3$.

\subsection*{From patterns to hypergraphs}
For a set $A$ of positive integers, the \emph{arithmetic triple system} $H_{A,N}$ is the tripartite $3$-graph with edges $\{(u,0),(u+s,1),(u+2s,2)\}$ for $u\in[N]$ and $s\in A$ (\cref{sec:arith}). Wickets and $3\times 3$ grids in arithmetic triple systems correspond to pentagons and hexagons in the set of differences (\cref{prop:dictionary,prop:hexdict}). Five edges on at most nine vertices form a triangle or a wicket (\cref{lem:structure}). Triangle-free six-edge configurations on at most ten vertices are the grid and one other configuration $W^+$, which never occurs in arithmetic triple systems by a closure lemma (\cref{lem:closure}). A carry-free base expansion (\cref{lem:base}) moves sets from $\F_q^k$ to $[N]$.

\subsection*{Upper bounds and exactness}
\Cref{sec:upper} addresses the matching side. A $3$-term progression in $A$ forces, for every $e\ge5$, $e$ edges on at most $e+4$ vertices in $H_{A,N}$ (\cref{lem:APforce}). With the dictionaries, this makes the reduction exact. $H_{A,N}$ is $(9,5)$-free if and only if $A$ has no progression and no pentagon, and $(10,6)$-free if and only if $A$ has no hexagon (\cref{thm:exact}). Two consequences follow.
\begin{itemize}
\item Over $\F_p^n$, the Ellenberg--Gijswijt bound gives \cref{conj:GL} for arithmetic triple systems for \emph{every} $u$ (with $p>u/3+3$). For $u\in\{9,10,11\}$ and $p\equiv1\pmod 3$, the optimal exponent lies in $[5/3,1+\lambda_p]$, with $\lambda_7=0.934\ldots$ (\cref{thm:ffmodel}).
\item Over $\Z$, \cref{conj:GL} for arithmetic triple systems is equivalent to a power saving for progression- and pentagon-free sets ($u=9$), or for hexagon-free sets ($u=10$).
\end{itemize}
Among algebraic constructions the exponent $2/3$ is sharp. No progression-free graph of a polynomial map of degree at most $3$ beats it (\cref{prop:CW}), and no twist of the norm graph helps for pentagons (\cref{prop:pentagon-twist}).

\subsection*{A general criterion}
\Cref{sec:criterion} explains which configurations norm-type constructions avoid. Every configuration $F$ and class assignment $\kappa$ give a linear system $\Sigma_{F,\kappa}$ whose solutions are $y_r=c+\sum_ip_{r,i}d_i$ for a point set $P=\{p_r\}$, the \emph{shape}. Let $W_P$ be the space of quadratic forms that are affine on $P$.
\begin{itemize}
\item The norm graph $V_q$ contains a non-constant solution if and only if $W_P(\F_q)$ contains a form of rank $1$ or an anisotropic form of rank $2$ (\cref{thm:criterion}). For planar shapes this is a statement about conics: $V_q$ avoids the pattern exactly when every conic through $P$ is of hyperbolic type (\cref{cor:conic}). For the pentagon the conic is $x^2-xy+y^2=1$, which explains the condition $q\equiv1\pmod3$.
\item Some lattice sphere contains the pattern if and only if $W_P(\Q)$ contains a positive semidefinite form whose affine part vanishes on its radical; if not, Behrend's construction avoids it (\cref{thm:sphere-crit}). The wicket is the basic configuration separating the two criteria.
\item For planar patterns lying on at most one conic, Behrend's method fails only for ellipses (and trivially for pairs of parallel lines), and for ellipses norm graphs give exponent $2/3$ (\cref{thm:planar}). Every level-set construction with symmetric invariants of bounded degree fails for ellipses too, and for the hexagon and pentagon every symmetric invariant fails (\cref{thm:symmetric}). For five- and six-point patterns this beats random deletion, which gives an infinite family of new bounds, for instance for any five lattice points on a circle.
\item The twisted norm graph avoids the pattern when, in addition, the cubic forms attached to the linear relations of $P$ that are invisible to quadrics vanish only on finitely many rational lines (\cref{thm:twist-crit}).
\end{itemize}
For triangle-free configurations without dangling edges and with at most $8$ edges, \cref{thm:small} gives a complete answer; part of it rests on a finite certificate check, and the certificates and checking code are public~\cite{code}. A freeness argument with \emph{any} set proves a non-trivial lower bound only if the configuration contains a wicket, apart from two explicit exceptions, where it needs a progression-free set. So the exponents are attached to the wicket and the grid. The constructions have rate at most $3/4$, so they cannot beat deletion for $u\ge13$. For $u=12$ the freeness method fails for \emph{every} set (\cref{prop:cut}).

\subsection*{Triangles and grids}
In every subnet of the $3$-net of an abelian group, a triangle-free graph is grid-free if and only if it is $(10,6)$-free (\cref{thm:nets}). So within the class of constructions used here and by F\"uredi and Ruszink\'o, their problem for $r=3$ and the triangle-free Gowers--Long problem for $u=10$ coincide (\cref{cor:nets}). This fails for general linear $3$-graphs and for non-abelian nets, because of $W^+$.

\subsection*{Organisation}
\Cref{sec:config} proves the structural lemmas, and \cref{sec:arith} translates configurations into patterns. \Cref{sec:base} transfers free sets from finite groups to the integers. \Cref{sec:norm,sec:twist} prove \cref{thm:normgraph,thm:twisted}, and \cref{sec:proofs} proves the main theorems. \Cref{sec:upper} proves the upper bounds and the exactness of the reduction, and \cref{sec:nets} treats abelian nets and the F\"uredi--Ruszink\'o problem. \Cref{sec:criterion} develops the general criteria, \cref{sec:limits} discusses the limits of the method, \cref{sec:framework} records exponents of systems and computations, and \cref{sec:open} lists open problems. Apart from parts (b) and (c) of \cref{thm:small}, the second statement of \cref{prop:cut} and \cref{ex:F8}, whose proofs are checks of explicit certificates, none of the proofs depends on computation.

\section{Configurations}\label{sec:config}

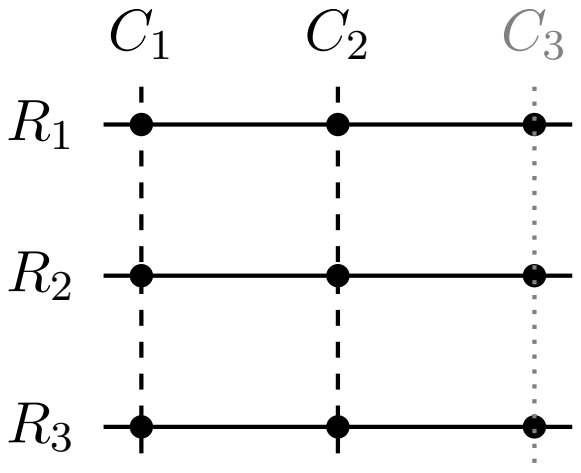
\begin{figure}[ht]
\centering
\begin{tikzpicture}[scale=1.0]
  \foreach \i in {0,1,2} { \foreach \j in {0,1,2} { \fill (\j*1.3,-\i*1.0) circle (2.2pt); } }
  \foreach \i in {0,1,2} { \draw[thick] (-0.25,-\i*1.0) -- (2.85,-\i*1.0); }
  \foreach \j in {0,1} { \draw[thick,dashed] (\j*1.3,0.25) -- (\j*1.3,-2.25); }
  \draw[thick,dotted,gray] (2.6,0.25) -- (2.6,-2.25);
  \node[left] at (-0.3,0) {$R_1$}; \node[left] at (-0.3,-1) {$R_2$}; \node[left] at (-0.3,-2) {$R_3$};
  \node[above] at (0,0.3) {$C_1$}; \node[above] at (1.3,0.3) {$C_2$}; \node[above,gray] at (2.6,0.3) {$C_3$};
\end{tikzpicture}
\caption{The wicket: rows $R_1,R_2,R_3$ (solid) and columns $C_1,C_2$ (dashed); $9$ vertices and $5$ edges. Adding the dotted column $C_3$ gives the $3\times3$ grid.}
\label{fig:wicket}
\end{figure}

All configurations are linear $3$-graphs without isolated vertices. A \emph{triangle} is a set of three edges that pairwise meet in three distinct vertices; it spans six vertices. The \emph{$3\times3$ grid} $G$ has vertices $P_{ij}$ ($1\le i,j\le3$), \emph{rows} $R_i=\{P_{i1},P_{i2},P_{i3}\}$ and \emph{columns} $C_j=\{P_{1j},P_{2j},P_{3j}\}$. The \emph{wicket} $W$ consists of the three rows and the first two columns (\cref{fig:wicket}). Its \emph{free ends} are its degree-one vertices $P_{13},P_{23},P_{33}$. An edge is \emph{pendant} if it contains a vertex of degree one.

\begin{lemma}\label{lem:structure}
A linear $3$-graph $F$ with exactly five edges and at most nine vertices contains a triangle or is a wicket. The wicket has exactly nine vertices.
\end{lemma}

For tripartite $F$ this is Claim~1 of F\"uhrer and Solymosi~\cite{FS}. We give a short proof that does not use tripartiteness.

\begin{proof}
Let $V$ be the vertex set and $d(v)$ the degree of $v$. The five edges contain $15$ incidences, so
\begin{equation}\label{eq:excess}
  \sum_{v\in V}\big(d(v)-1\big)=15-|V|\ \ge\ 6.
\end{equation}

\emph{Case 1: all degrees are at most $2$.} Let $\Gamma$ be the graph on the five edges of $F$ in which two edges are adjacent if they intersect. By linearity, each vertex of degree $2$ gives exactly one edge of $\Gamma$, so $\Gamma$ has at least $6$ edges, and distinct edges of $\Gamma$ come from distinct vertices of $F$. Hence a triangle of $\Gamma$ is a triangle of $F$. Suppose $\Gamma$ has no triangle. By Mantel's theorem, a triangle-free graph on five vertices has at most six edges, with equality only for $K_{2,3}$. So $\Gamma=K_{2,3}$, equality holds in~\eqref{eq:excess}, and $|V|=9$.

Call the two edges of degree $3$ in $\Gamma$ columns and the other three rows. Each column meets each row in one vertex, and these three vertices are distinct, so they make up the whole column. The columns are disjoint and the rows are pairwise disjoint. Each row has two vertices on the columns and one further vertex. This is exactly the wicket.

\emph{Case 2: some vertex $v$ has degree at least $4$.} Four edges through $v$ already cover $1+4\cdot2=9$ vertices. So $d(v)=4$, $|V|=9$, and the fifth edge $e_5$ avoids $v$ and lies inside the union of the four edges through $v$. These four edges pairwise meet only at $v$, so the vertices of $e_5$ lie on distinct edges through $v$, say $e_5\cap e_i=\{a\}$ and $e_5\cap e_j=\{b\}$. Then $e_5,e_i,e_j$ meet pairwise in the distinct vertices $a,b,v$, which is a triangle.

\emph{Case 3: the maximum degree is $3$.} Let $e_1,e_2,e_3$ be the edges through a vertex $v$ of degree $3$; they cover $7$ vertices. Suppose $F$ has no triangle.

The edge $e_4$ does not contain $v$. If $e_4$ met two of $e_1,e_2,e_3$ (necessarily away from $v$), then together with $v$ we would get a triangle. So $e_4$ meets at most one of them, in one vertex, and contributes at least $2$ new vertices.

Likewise $e_5$ avoids $v$ and meets at most one of $e_1,e_2,e_3$, in at most one vertex. By linearity it also meets $e_4$ in at most one vertex. So at most two vertices of $e_5$ lie in $e_1\cup\dots\cup e_4$, and $e_5$ contributes at least one new vertex. Then $|V|\ge7+2+1=10$, a contradiction.
\end{proof}

\begin{lemma}\label{lem:pendant}
Let $6\le e\le 7$. Every $3$-graph with $e$ edges on at most $e+4$ vertices contains one with $e-1$ edges on at most $e+3$ vertices.
\end{lemma}

\begin{proof}
If some edge is pendant, deleting it removes at least one vertex. Otherwise every degree is at least $2$, so $2|V|\le3e$ and $|V|\le\lfloor 3e/2\rfloor\le e+3$. In that case deleting any edge works.
\end{proof}

\begin{lemma}\label{lem:class106}
A triangle-free linear $3$-graph $F$ with six edges on at most ten vertices is either the grid $G$ or the graph $W^+$. Here $W^+$ is a wicket together with one edge consisting of two of its free ends and a new vertex.
\end{lemma}

\begin{proof}
\emph{Case 1: $F$ has a pendant edge $e$.} Then $F-e$ has five edges on at most nine vertices and no triangle. By \cref{lem:structure} it is a wicket on exactly nine vertices. Hence $e$ has exactly one vertex outside the wicket and two vertices $x=P_{ij}$, $y=P_{kl}$ inside it. Linearity gives $i\ne k$, and also $j\ne l$ if $j,l\le2$.

Suppose $j\le2$, so that $x$ lies on the column $C_j$. Then $P_{kj}$ differs from $x$ (as $k\ne i$) and from $y$ (as $l\ne j$). So the edges $e$, $C_j$, $R_k$ pairwise meet in the three distinct vertices $x$, $P_{kj}$, $y$, which is a triangle. Hence $j=3$, and by symmetry $l=3$, so $F=W^+$.

\emph{Case 2: no pendant edge.} Then every degree is at least $2$, so $|V|\le9$. For any edge $e$, $F-e$ is a wicket on nine vertices, so $e$ lies inside the wicket's vertex set. The free ends of the wicket have degree at least $2$ in $F$, so all three lie on $e$, and $F=G$.
\end{proof}

\section{Arithmetic triple systems}\label{sec:arith}

Throughout, $A$ is a finite set of positive integers and $N\ge\max A$. The \emph{arithmetic triple system} $H_{A,N}$ has vertex classes $V_k=\{(w,k):1\le w\le(k+1)N\}$ for $k=0,1,2$, and edges
\[
  e(u,s)=\{(u,0),\ (u+s,1),\ (u+2s,2)\}\qquad(u\in[N],\ s\in A).
\]
We call $s$ the \emph{difference} of $e(u,s)$ and $w$ the \emph{value} of the vertex $(w,k)$. The same definition with $u$ ranging over an abelian group $\Gamma$ and $A\subseteq\Gamma$ gives $H_A$, with vertex classes $\Gamma\times\{k\}$. A vertex of $H_{A,N}$ has \emph{class} $k$ if it lies in $V_k$. A vertex of class $k$ with value $w$ lies on $e(u,s)$ if and only if $w=u+ks$. We write $\kappa(q)$ for the class of a vertex $q$.

\begin{lemma}\label{lem:basic}
$H_{A,N}$ is a tripartite linear $3$-graph with at most $6N$ vertices and exactly $N|A|$ edges. Two distinct edges sharing a vertex have distinct differences.
\end{lemma}

\begin{proof}
The edge $e(u,s)$ has one vertex in each class, and $u+ks\le3N$. Its class-$0$ and class-$1$ vertices determine $u$ and $s$, so $(u,s)\mapsto e(u,s)$ is injective.

Suppose $e(u,s)$ and $e(u',s')$ share vertices of two classes $k\ne k'$. Then $u+ks=u'+ks'$ and $u+k's=u'+k's'$, and subtracting gives $s=s'$ and then $u=u'$. So the graph is linear.

Finally, if $e(u,s)$ and $e(u',s)$ share a vertex of class $k$, then $u+ks=u'+ks$, so $u=u'$.
\end{proof}

\begin{lemma}[Cycle identity]\label{lem:cycle}
Let $e_1,\dots,e_r$ be edges of $H_{A,N}$ with differences $s_1,\dots,s_r$. Suppose $e_j$ and $e_{j+1}$ meet in a vertex $q_j$ for $j=1,\dots,r$, with indices modulo $r$. Then
\[
  \sum_{j=1}^{r}\big(\kappa(q_j)-\kappa(q_{j-1})\big)\,s_j=0 .
\]
\end{lemma}

\begin{proof}
Write $e_j=e(u_j,s_j)$. The vertex $q_j$ gives $u_j+\kappa(q_j)s_j=u_{j+1}+\kappa(q_j)s_{j+1}$. Summing over $j$, the $u_j$ cancel:
\[
  0=\sum_j\kappa(q_j)\,(s_j-s_{j+1})=\sum_j\big(\kappa(q_j)-\kappa(q_{j-1})\big)s_j. \qedhere
\]
\end{proof}

\subsection{Triangles and wickets}
For variables $y=(y_1,\dots,y_5)$, playing the roles of the differences of $(R_1,R_2,R_3,C_1,C_2)$, define
\begin{align*}
  \Sigma_1:&\quad -y_1+y_2+y_4-y_5=0,\qquad -y_1-2y_3+2y_4+y_5=0;\\
  \Sigma_2:&\quad -2y_1-y_2+y_4+2y_5=0,\qquad -2y_1-y_3+2y_4+y_5=0,
\end{align*}
and let $\Pi$ be the equation $y_1-2y_2+y_3=0$. All coefficient rows sum to $0$. In both systems, a suitable combination of the two equations gives
\begin{equation}\label{eq:Lsigma}
  y_2+3y_4=2y_1+2y_3,
\end{equation}
namely their sum for $\Sigma_1$, and twice the second minus the first for $\Sigma_2$. This is Ruzsa's equation $x+3y=2z+2w$ with $(x,y,z,w)=(y_2,y_4,y_1,y_3)$.

\begin{remark}\label{rem:swap}
$\Sigma_2$ is $\Sigma_1$ with $y_1$ and $y_3$ swapped. The second rows agree after the swap, and the first row of $\Sigma_2$ equals the second row of swapped $\Sigma_1$ minus its first row. This change of rows is unimodular, so the two systems have the same solutions, up to the swap, in every abelian group. Thus $\Sigma_1$ and $\Sigma_2$ are equivalent for all purposes below. We keep both because each arises directly from a class pattern.
\end{remark}

\begin{definition}[Pentagons]\label{def:pentagon}
Let $\Gamma$ be an abelian group. A set $A\subseteq\Gamma$ contains a \emph{pentagon} if there are $c,d_0,d_1\in\Gamma$ with $(d_0,d_1)\ne(0,0)$ and
\[
  c-d_0,\ c+d_0,\ c-d_1,\ c+d_1,\ c+d_0+d_1\in A .
\]
\end{definition}

The name reflects that these are five of the six points $c\pm d_0$, $c\pm d_1$, $c\pm(d_0+d_1)$ of a hexagon (\cref{sec:hex}).

\begin{lemma}\label{lem:pentagon}
Let $\Gamma$ be an abelian group of odd order. The non-constant solutions of $\Sigma_1$ in $\Gamma^5$ are exactly the tuples
\[
  (y_1,\dots,y_5)=(c-d_1,\ c-d_0,\ c+d_0+d_1,\ c+d_0,\ c+d_1),\qquad (d_0,d_1)\ne(0,0).
\]
The non-constant solutions of $\Sigma_2$ are the same tuples with $y_1$ and $y_3$ exchanged. In particular, $A\subseteq\Gamma$ has no non-constant solution of $\Sigma_1$ or $\Sigma_2$ if and only if $A$ contains no pentagon.
\end{lemma}

\begin{proof}
Substituting shows that these tuples solve $\Sigma_1$. Conversely, let $y$ solve $\Sigma_1$, and put $c=(y_2+y_4)/2$, $d_0=(y_4-y_2)/2$ and $d_1=y_5-c$, which is possible since $2$ is invertible. Then $y_2=c-d_0$, $y_4=c+d_0$ and $y_5=c+d_1$. The first equation gives $y_1=y_2+y_4-y_5=c-d_1$. The second gives $2y_3=2y_4+y_5-y_1=2c+2d_0+2d_1$. The tuple is constant exactly when $d_0=d_1=0$. The statement for $\Sigma_2$ follows from \cref{rem:swap}.
\end{proof}

\begin{proposition}[Dictionary I]\label{prop:dictionary}
\begin{enumerate}[label=(\alph*)]
\item If $H_{A,N}$ contains a triangle, then $A$ contains distinct $a,b,c$ with $a+c=2b$.
\item If $H_{A,N}$ contains a wicket, then for some $\eps\in\{1,2\}$ the system $\Sigma_\eps$ has a non-constant solution in $A^5$.
\end{enumerate}
\end{proposition}

\begin{proof}
(a) Let $e_1,e_2,e_3$ meet pairwise in distinct vertices $q_1=e_1\cap e_2$, $q_2=e_2\cap e_3$, $q_3=e_3\cap e_1$. Any two of the $q_j$ lie on a common edge, so their classes are distinct and form a permutation of $(0,1,2)$. The coefficients $\kappa(q_j)-\kappa(q_{j-1})$ in \cref{lem:cycle} are nonzero, sum to $0$ and lie in $\{\pm1,\pm2\}$. So one of them is $\pm2$ and the other two are $\mp1$, which gives $2s_a=s_b+s_c$ with $\{a,b,c\}=\{1,2,3\}$. If two of the $s_j$ were equal, all three would be. Then two edges sharing a vertex would have the same difference, contradicting \cref{lem:basic}.

(b) Let $P_{ij}=R_i\cap C_j$. The vertices of $C_1$ have distinct classes; relabel the rows so that $\kappa(P_{i1})=i-1$. The vertices of $C_2$ also have distinct classes, and $\kappa(P_{i2})\ne\kappa(P_{i1})$ because both lie on $R_i$. So $\kappa(P_{i2})\equiv i-1+\eps\pmod3$ for some $\eps\in\{1,2\}$.

Apply \cref{lem:cycle} to the $4$-cycles $(R_1,C_1,R_2,C_2)$ and $(R_1,C_1,R_3,C_2)$, with consecutive intersections $(P_{11},P_{21},P_{22},P_{12})$ and $(P_{11},P_{31},P_{32},P_{12})$. Write $y=(s_{R_1},s_{R_2},s_{R_3},s_{C_1},s_{C_2})$.

For $\eps=1$ the classes of the column-$2$ points are $(1,2,0)$, and the two cycles give
\[
 -y_1+y_4+y_2-y_5=0,\qquad -y_1+2y_4-2y_3+y_5=0,
\]
which is $\Sigma_1$.

For $\eps=2$ the classes of the column-$2$ points are $(2,0,1)$, and the two cycles give
\[
 -2y_1+y_4-y_2+2y_5=0,\qquad -2y_1+2y_4-y_3+y_5=0,
\]
which is $\Sigma_2$.

The solution is non-constant, because $R_1$ and $C_1$ share $P_{11}$ and so have different differences.
\end{proof}

Part~(a) is the Ruzsa--Szemer\'edi observation~\cite{RS}. F\"uhrer and Solymosi~\cite{FS} derived the analogous wicket equations for their construction over $\mathbb F_3^n$, where the system collapses because of characteristic $3$.

\begin{theorem}\label{thm:transfer95}
If $A\subseteq[N]$ has no $3$-term progression and no non-constant solution of $\Sigma_1$ or $\Sigma_2$, then $H_{A,N}$ is a tripartite linear $3$-graph on at most $6N$ vertices with $N|A|$ edges which is $(9,5)$-free, and hence also $(10,6)$-free and $(11,7)$-free.
\end{theorem}

\begin{proof}
By \cref{prop:dictionary}, $H_{A,N}$ contains no triangle and no wicket, so it is $(9,5)$-free by \cref{lem:structure}. By \cref{lem:pendant}, every $(10,6)$-configuration contains a $(9,5)$-configuration, and every $(11,7)$-configuration contains a $(10,6)$-configuration.
\end{proof}

\begin{remark}[Ruzsa's equation]\label{rem:ruzsa}
Let $A$ have no solution of $x+3y=2z+2w$ other than $x=y=z=w$.
\begin{itemize}
\item $A$ has no $3$-term progression, since $(x,y,z,w)=(a+2d,a,a+d,a)$ is a solution.
\item $A$ is $\Sigma_\eps$-free. By~\eqref{eq:Lsigma}, a solution of $\Sigma_\eps$ yields a solution $(y_2,y_4,y_1,y_3)$ of Ruzsa's equation. If that solution is constant, the first equation of $\Sigma_\eps$ forces $y_5$ to equal the common value.
\end{itemize}
This recovers~\cite[Proposition~4.14]{GL}, and with~\cite{HS} it gives $\ex_9(n)\ge n^{1+\log15/(3\log5)-o(1)}$, where $\log15/(3\log5)=0.56086\ldots$. The converse fails: avoiding two equations in five variables is strictly weaker than avoiding one equation in four, and \cref{thm:nine} exploits this gap.
\end{remark}

\subsection{Weights and the closure lemma}
Put $\omega_0=1$, $\omega_1=-2$, $\omega_2=1$. The vertices of $e(u,s)$ in classes $0,1,2$ have values $u,u+s,u+2s$, so
\begin{equation}\label{eq:weight}
  \sum_{k=0}^{2}\omega_k\,x_k=0\qquad\text{for every edge, where $x_k$ is the value of its class-$k$ vertex.}
\end{equation}
By linearity, two vertices of different classes lie on at most one edge. If they do, the value of its third vertex is determined by~\eqref{eq:weight}.

In a copy of $W$ or $G$, let $L(i,j)=\kappa(P_{ij})$. Each edge meets every class once. So $L$ restricted to the columns $C_1,C_2$ of a wicket is a $3\times2$ Latin rectangle, and for a grid $L$ is a Latin square. For a wicket, $L(i,3)$ is the class of the free end of $R_i$, which is the class missing from row $i$. A $3\times2$ Latin rectangle completes uniquely to a Latin square, so the free ends have distinct classes.

\begin{lemma}[Closure]\label{lem:closure}
Let rows $R_1,R_2,R_3$ and columns $C_1,C_2$ form a wicket in $H_{A,N}$. If an edge $E$ contains two of the free ends $P_{13},P_{23},P_{33}$, then it contains the third.
\end{lemma}

\begin{proof}
Say $E\ni P_{13},P_{23}$. Since $L(1,3)\ne L(2,3)$, the third vertex $Q$ of $E$ has the remaining class $L(3,3)$.

Let $x_{ij}$ be the value of $P_{ij}$ and put $w_{ij}=\omega_{L(i,j)}x_{ij}$. By~\eqref{eq:weight}, every row of $(w_{ij})$ sums to $0$, and so do its first two columns. Summing all entries first by rows and then by columns shows that the third column also sums to $0$:
\[
  \omega_{L(1,3)}x_{13}+\omega_{L(2,3)}x_{23}+\omega_{L(3,3)}x_{33}=0 .
\]
On the other hand,~\eqref{eq:weight} for $E$ reads $\omega_{L(1,3)}x_{13}+\omega_{L(2,3)}x_{23}+\omega_{L(3,3)}\,\mathrm{val}(Q)=0$. Since $\omega_k\ne0$, we get $\mathrm{val}(Q)=x_{33}$. As $Q$ and $P_{33}$ have the same class and the same value, $Q=P_{33}$.
\end{proof}

In particular $W^+$ never occurs in an arithmetic triple system, although it occurs in general linear $3$-graphs. Grid-freeness on its own is a much weaker requirement: there are grid-free linear $3$-graphs with $\Theta(n^2)$ edges~\cite{GS}. In the arithmetic setting, the whole difficulty lies in combining grid-freeness with triangle-freeness. In the language of $3$-nets this is a closure condition of Thomsen type, and it holds because the net comes from an abelian group.

\subsection{Grids and hexagons}\label{sec:hex}

\begin{definition}
Let $\Gamma$ be $\Z$ or an abelian group of odd order. A set $A\subseteq\Gamma$ contains a \emph{hexagon} if there are $c,d_0,d_1,d_2\in\Gamma$ with
\[
  d_0+d_1+d_2=0,\qquad (d_0,d_1,d_2)\ne(0,0,0),\qquad c\pm d_0,\ c\pm d_1,\ c\pm d_2\in A .
\]
Otherwise $A$ is \emph{hexagon-free}.
\end{definition}

Degenerate hexagons count. Taking $d_0=0$ gives the progression $c-d_1,c,c+d_1$, so hexagon-free sets have no $3$-term progressions. Every hexagon contains a pentagon (take the five points other than $c-d_0-d_1$), so pentagon-free sets are hexagon-free. With $a=d_0$ and $b=d_1$, a hexagon is the pattern $\{c\pm a,\ c\pm b,\ c\pm(a+b)\}$, the image of a regular hexagon of the triangular lattice under a linear map.

\begin{proposition}[Radius form]\label{prop:radius}
For $A\subseteq\Z$ and $c\in\Z$ let $D_c(A)=\{d\ge0:c-d,\ c+d\in A\}$. Then $A$ is hexagon-free if and only if, for every $c$, there are no $x,y,z\in D_c(A)$ with $x+y=z\ge1$.
\end{proposition}

\begin{proof}
A hexagon gives $|d_0|,|d_1|,|d_2|\in D_c(A)$. Negating all $d_j$ gives the same hexagon, so we may assume that two of them, say $d_0,d_1$, are non-negative. Then $|d_2|=d_0+d_1\ge1$. Conversely, $x+y=z\ge1$ in $D_c(A)$ gives the hexagon $(d_0,d_1,d_2)=(x,y,-z)$.
\end{proof}

\begin{proposition}[Dictionary II; cf.~{\cite[Lemma~2.10]{FR}}]\label{prop:hexdict}
Let the rows $R_i=e(u_i,s_i)$ and columns $C_j=e(v_j,t_j)$ form a grid in $H_{A,N}$. After relabelling the rows and the columns by $\{0,1,2\}$, there are integers $c,d_0,d_1,d_2$ with $d_0+d_1+d_2=0$, not all zero, such that
\[
  t_j=c+d_j\quad(j=0,1,2),\qquad s_0=c-d_1,\quad s_1=c-d_0,\quad s_2=c-d_2 .
\]
In particular $A$ contains a hexagon.
\end{proposition}

\begin{proof}
Every Latin square of order $3$ on $\{0,1,2\}$ has the form $\sigma(i)+\tau(j)\bmod3$ for permutations $\sigma,\tau$. Indeed, there are $36$ pairs $(\sigma,\tau)$, each square arises from exactly three of them (namely $(\sigma+k,\tau-k)$), and there are $12$ Latin squares. So after relabelling we may assume $L(i,j)\equiv i+j\pmod3$, with $L(i,j)\in\{0,1,2\}$.

The vertex $P_{ij}$ gives $u_i+L(i,j)s_i=v_j+L(i,j)t_j$. For rows $i,k$ and columns $j,l$, the alternating sum of the four corresponding equations eliminates $u$ and $v$:
\[
  L(i,j)(s_i-t_j)-L(i,l)(s_i-t_l)-L(k,j)(s_k-t_j)+L(k,l)(s_k-t_l)=0 .
\]
The choices $(i,k;j,l)=(0,1;0,1)$, $(0,1;0,2)$ and $(0,2;0,1)$ give, respectively,
\[
  s_0+t_1=s_1+t_0,\qquad 2s_0+s_1=t_0+2t_2,\qquad s_0+2s_2=2t_0+t_1 .
\]
Put $2c=s_0+t_1$ and $d_j=t_j-c$. Then $s_0=c-d_1$ and $s_1=c-d_0$. Substituting, the second equation becomes $2(d_0+d_1+d_2)=0$, and the third becomes $s_2=c-d_2$. Since $t_0+t_1+t_2=3c$ and $2c\in\Z$, we get $c\in\Z$, so all $d_j$ are integers.

Finally, $R_i$ and $C_j$ share a vertex, so $s_i\ne t_j$ by \cref{lem:basic}. Hence not all $d_j$ vanish.
\end{proof}

\begin{remark}
The converse also holds. Given a hexagon in $A$, define $s_i,t_j$ as displayed. The system $u_i-v_j=L(i,j)(t_j-s_i)$ is solvable exactly when all alternating $2\times2$ sums of its right-hand side vanish. These sums span a space of linear forms in $(s,t)$ of rank $3$, spanned by the three equations displayed above, and the displayed parametrisation satisfies them. Adding a common constant to all $u_i,v_j$ puts every value in range once $N\ge C\max A$. So every hexagon in $A$ is realised by six edges of $H_{A,N}$ satisfying the incidences of a grid. Only the direction proved above is used for lower bounds.
\end{remark}

Order the variables as $y=(s_0,s_1,s_2,t_0,t_1,t_2)$ and define the \emph{hexagon system}
\[
  \cG:\qquad y_2+3y_4=2y_1+2y_3,\qquad y_5+2y_4=y_1+2y_3,\qquad y_6+2y_4=2y_1+y_3 .
\]
(Its first equation is again Ruzsa's equation~\eqref{eq:Lsigma}.) The map
\[
  (c,d_0,d_1)\longmapsto(c-d_1,\ c-d_0,\ c+d_0+d_1,\ c+d_0,\ c+d_1,\ c-d_0-d_1)
\]
is a bijection from $\Gamma^3$ onto the solutions of $\cG$ in $\Gamma^6$, for every abelian group $\Gamma$. Its inverse is $(y_1,y_3,y_4)\mapsto(c,d_0,d_1)=(y_1+y_3-y_4,\ 2y_4-y_1-y_3,\ y_3-y_4)$, and substituting into the three equations shows that they hold identically. Writing $d_2=-d_0-d_1$, the solutions are exactly the tuples $(c-d_1,c-d_0,c-d_2,c+d_0,c+d_1,c+d_2)$. Constant tuples correspond to $d_0=d_1=0$. So the conclusion of \cref{prop:hexdict} says that $(s_0,s_1,s_2,t_0,t_1,t_2)$ is a non-constant solution of $\cG$ in $A^6$. In $\Z$ and in every abelian group of odd order, $A$ is $\cG$-free if and only if it is hexagon-free.

\begin{theorem}\label{thm:reduction}
If $A\subseteq[N]$ is hexagon-free, then $H_{A,N}$ is a tripartite linear $3$-graph on at most $6N$ vertices with $N|A|$ edges which is $(10,6)$-free and $(11,7)$-free.
\end{theorem}

\begin{proof}
A hexagon-free $A$ has no $3$-term progression, so $H_{A,N}$ has no triangle by \cref{prop:dictionary}(a). Let $F\subseteq H_{A,N}$ have six edges on at most ten vertices. By \cref{lem:class106}, $F$ is $G$ or $W^+$. A copy of $G$ gives a hexagon in $A$ by \cref{prop:hexdict}, which is impossible. A copy of $W^+$ is impossible by \cref{lem:closure}: the sixth edge would pass through the third free end, which is not a new vertex. So $H_{A,N}$ is $(10,6)$-free, and by \cref{lem:pendant} it is $(11,7)$-free.
\end{proof}

\section{From finite groups to the integers}\label{sec:base}

A \emph{system} $\Sigma$ in $s$ variables is a finite set of equations $\sum_{i=1}^sa_{ri}y_i=0$ with integer coefficients and $\sum_ia_{ri}=0$ for every $r$, so constant tuples are always solutions. For an abelian group $G$, a set $X\subseteq G$ is \emph{$\Sigma$-free} if every solution of $\Sigma$ in $X^s$ is constant. For a finite family $\cS$ of systems, $X$ is \emph{$\cS$-free} if it is $\Sigma$-free for every $\Sigma\in\cS$.

We use the systems $\Sigma_1,\Sigma_2$ and $\Pi$ and the hexagon system $\cG$ of \cref{sec:arith}. In a group of odd order:
\begin{itemize}
\item $\{\Sigma_1,\Sigma_2\}$-freeness means pentagon-freeness (\cref{lem:pentagon});
\item $\cG$-freeness means hexagon-freeness;
\item $\Pi$-freeness means the absence of $3$-term progressions;
\item pentagon-freeness implies hexagon-freeness, which implies $\Pi$-freeness.
\end{itemize}
Over $\Z$, $\cG$-freeness again means hexagon-freeness (\cref{sec:hex}).

\begin{lemma}[Base expansion]\label{lem:base}
Let $\cS$ be a finite family of systems, and let $C\ge1$ be at least the sum of the positive coefficients of every equation in $\cS$. Let $X\subseteq\Z_m^k$ be $\cS$-free, where $\Z_m$ is identified with $\{0,\dots,m-1\}$. For $d\ge1$ let $M=1+C(m^d-1)$ and
\[
  Z_d=\Big\{\,1+\sum_{i=1}^{k}M^{i-1}\sum_{j=1}^{d}x_{j,i}\,m^{j-1}\ :\ x_1,\dots,x_d\in X\Big\},
\]
where $x_{j,i}$ is the $i$-th coordinate of $x_j$. Then $Z_d\subseteq[M^k]\subseteq[(Cm^d)^k]$, $|Z_d|=|X|^d$, and $Z_d$ is $\cS$-free as a set of integers.
\end{lemma}

\begin{proof}
Let $Y=\{\sum_jx_jm^{j-1}\}\subseteq\{0,\dots,m^d-1\}^k$, computed coordinatewise in $\Z^k$. Then $|Y|=|X|^d$, and $Z_d$ is the image of $Y$ under the map $y\mapsto1+\sum_iy_iM^{i-1}$, which is injective since $0\le y_i<M$.

\emph{No carries.} Suppose $(z^1,\dots,z^s)\in Z_d^s$ solves an equation $\sum_ia_iy_i=0$ of $\cS$, with $z^l=1+\sum_iy^l_iM^{i-1}$. Since $\sum_la_l=0$, we get $0=\sum_iM^{i-1}D_i$ with $D_i=\sum_la_ly^l_i$. The positive and the negative parts of $D_i$ are each at most $C(m^d-1)$, so $|D_i|<M$, and hence every $D_i=0$. Thus the tuple $(y^l)$ solves the same equations in $\Z^k$.

\emph{Lowest non-constant level.} Write $y^l=\sum_jx^l_jm^{j-1}$ and suppose $(y^l)$ is not constant. Let $J$ be the smallest level at which $(x^1_J,\dots,x^s_J)$ is not constant. Levels below $J$ contribute $0$ to each equation, because the coefficient rows sum to zero. Dividing by $m^{J-1}$ and reducing modulo $m$ shows that $(x^l_J)$ is a non-constant solution in $X^s$, which is a contradiction.
\end{proof}

\section{The norm graph}\label{sec:norm}

Throughout, $q$ is an odd prime power, $\K=\F_{q^2}$, and $x\mapsto\bar x=x^q$ is the nontrivial automorphism of $\K/\F_q$. Let $N(x)=x\bar x$ and $\Tr(x)=x+\bar x$. Viewing $\K$ as a $2$-dimensional $\F_q$-space, $N$ is a quadratic form with polar form $\Tr(x\bar y)$:
\begin{equation}\label{eq:polar}
  N(x+y)=N(x)+N(y)+\Tr(x\bar y),\qquad N(x+y)+N(x-y)=2N(x)+2N(y).
\end{equation}
It is anisotropic: $N(x)=0$ only for $x=0$. Each $\zeta\in\K$ is a root of $X^2-\Tr(\zeta)X+N(\zeta)$, and $N(\zeta)=\zeta^2$ for $\zeta\in\F_q$.

\begin{lemma}[No equilateral triangles]\label{lem:equilateral}
\begin{enumerate}[label=(\alph*)]
\item If $q\equiv1\pmod 3$ and $u,v\in\K$ satisfy $N(u)=N(v)=N(u+v)$, then $u=v=0$.
\item If $q\equiv2\pmod 3$, there is a primitive cube root of unity $\omega\in\K$ with $N(\omega)=N(1+\omega)=1$.
\end{enumerate}
\end{lemma}

\begin{proof}
(a) If $u=0$ then $N(v)=0$, so $v=0$. Otherwise put $\zeta=v/u$, so that $N(\zeta)=1$ and $N(1+\zeta)=1$. By~\eqref{eq:polar}, $N(1+\zeta)=1+\Tr(\zeta)+N(\zeta)=2+\Tr(\zeta)$, so $\Tr(\zeta)=-1$. Hence $\zeta$ is a root of $X^2+X+1$, that is, a primitive cube root of unity; note that the characteristic is not $3$. Since $3\mid q-1$, these roots lie in $\F_q$, and then $N(\zeta)=\zeta^2\ne1$, a contradiction.

(b) Since $3\nmid q-1$ but $3\mid q^2-1$, there is a primitive cube root of unity $\omega\in\K\setminus\F_q$. Its conjugate is $\bar\omega=\omega^q=\omega^2$ because $q\equiv2\pmod3$. So $N(\omega)=\omega^3=1$ and $\Tr(\omega)=\omega+\omega^2=-1$, which gives $N(1+\omega)=2+\Tr(\omega)=1$.
\end{proof}

\begin{proof}[Proof of \cref{thm:normgraph}]
Let $q\equiv1\pmod3$, and suppose that $c\pm d_0$, $c\pm d_1$ and $c+d_0+d_1$ lie in $V_q$, where $c=(\gamma,t)$ and $d_j=(\delta_j,\tau_j)$ with $\gamma,\delta_j\in\K$ and $t,\tau_j\in\F_q$. Membership means
\[
  t\pm\tau_j=N(\gamma\pm\delta_j)\quad(j=0,1),\qquad t+\tau_0+\tau_1=N(\gamma+\delta_0+\delta_1).
\]
Adding and subtracting the first equations and using~\eqref{eq:polar} gives
\[
  t=N(\gamma)+N(\delta_j)\quad\text{and}\quad\tau_j=\Tr(\gamma\bar\delta_j)\qquad(j=0,1).
\]
Hence $N(\delta_0)=N(\delta_1)$. The last equation now reads
\[
  N(\gamma)+N(\delta_0)+\Tr(\gamma\bar\delta_0)+\Tr(\gamma\bar\delta_1)=N(\gamma)+N(\delta_0+\delta_1)+\Tr\big(\gamma\,\overline{(\delta_0+\delta_1)}\big),
\]
so $N(\delta_0+\delta_1)=N(\delta_0)$. By \cref{lem:equilateral}(a), $\delta_0=\delta_1=0$, and then $\tau_0=\tau_1=0$. So $(d_0,d_1)=(0,0)$, and $V_q$ contains no pentagon. Hexagons and $3$-term progressions contain pentagons (\cref{sec:hex}).

Now let $q\equiv2\pmod3$, and take $\omega$ as in \cref{lem:equilateral}(b). Put $c=(0,1)$ and $d_j=(\omega^j,0)$ for $j=0,1,2$. Then $\sum_jd_j=0$, the $d_j$ are not all zero, and $c\pm d_j=(\pm\omega^j,1)\in V_q$ because $N(\pm\omega^j)=1$.
\end{proof}

\begin{remark}
$V_q$ is the affine part of an elliptic quadric in $\mathrm{PG}(3,q)$, so it is a classical cap: no three of its points are collinear (see e.g.~\cite{Hirschfeld}). The new point is that, for $q\equiv1\pmod3$, it also avoids the two-dimensional patterns needed here. For $q\equiv 2\pmod 3$ it contains the hexagon of sixth roots of unity at height $1$.
\end{remark}

\section{The twisted norm graph}\label{sec:twist}

\begin{proof}[Proof of \cref{thm:twisted}]
Suppose that $c\pm d_j\in A(q,B)$ for $j=0,1,2$, where $\sum_jd_j=0$. Write $c=(\gamma,\beta,t)$ and $d_j=(\delta_j,e_j,\tau_j)$ with $\gamma,\delta_j\in\K$ and $\beta,e_j,t,\tau_j\in\F_q$. Then $\beta\pm e_j\in B$ and
\[
  t\pm\tau_j=N(\gamma\pm\delta_j)+(\beta\pm e_j)^3 .
\]
Adding and subtracting, and using~\eqref{eq:polar},
\begin{align}
  t&=N(\gamma)+N(\delta_j)+\beta^3+3\beta e_j^2,\label{eq:tw-sum}\\
  \tau_j&=\Tr(\gamma\bar\delta_j)+3\beta^2e_j+e_j^3.\label{eq:tw-diff}
\end{align}
Sum~\eqref{eq:tw-diff} over $j$. Since $\sum_j\tau_j=0$, $\sum_j\delta_j=0$ and $\sum_je_j=0$, and since $e_0+e_1+e_2=0$ implies $\sum_je_j^3=3e_0e_1e_2$, we obtain
\[
  0=\Tr\Big(\gamma\,\overline{\textstyle\sum_j\delta_j}\Big)+3\beta^2\sum_je_j+\sum_je_j^3=3e_0e_1e_2 .
\]
The characteristic is not $3$, so some $e_j$ vanishes, say $e_0=0$ (the conditions are symmetric in $j$). Then $e_2=-e_1$, and $\beta-e_1,\beta,\beta+e_1\in B$. As $B$ has no $3$-term progression, $e_1=0$, so all $e_j=0$.

Now~\eqref{eq:tw-sum} gives $N(\delta_0)=N(\delta_1)=N(\delta_2)=N(\delta_0+\delta_1)$, so $\delta_0=\delta_1=\delta_2=0$ by \cref{lem:equilateral}(a), and then $\tau_j=0$ by~\eqref{eq:tw-diff}. Hence all $d_j=0$.
\end{proof}

\begin{remark}\label{rem:twist}
Three features of the construction deserve comment.
\begin{itemize}
\item \emph{The twist must be non-linear.} With a linear twist $b$ in place of $b^3$, the $b$-coordinate is unconstrained by the summed equation, and one obtains only a product-type construction.
\item \emph{$B$ need only avoid progressions.} It may contain hexagons that are not progressions; for example, $\{0,1,3,4\}\subseteq\F_{13}$ is progression-free but contains the hexagon with $c=2$ and $(d_0,d_1,d_2)=(1,1,-2)$, which the cube removes.
\item \emph{$A(q,B)$ is not pentagon-free} unless $B$ is. For pentagons there is no analogue of the summed identity, and the norm part absorbs any discrepancy in the $b$-coordinate (\cref{prop:pentagon-twist}).
\end{itemize}
\end{remark}

\section{Proofs of the main theorems}\label{sec:proofs}

\begin{proof}[Proof of \cref{thm:nine}]
Let $q=7$, so that $q\equiv1\pmod3$, and let $X=V_7\subseteq\Z_7^3$, with $|X|=49$. By \cref{thm:normgraph} and \cref{lem:pentagon}, $X$ is free of $\Sigma_1$, $\Sigma_2$ and $\Pi$. The positive coefficients of every equation in these systems sum to at most $3$.

Given large $N$, let $d$ be maximal with $(3\cdot7^d)^3\le N$, and let $Z=Z_d$ be the set of \cref{lem:base} with $m=7$, $k=3$, $C=3$. Then $Z\subseteq[N]$ is free of $\Sigma_1$, $\Sigma_2$ and $\Pi$, and $|Z|=49^d=7^{2d}$. Maximality of $d$ gives $7^{3d}>N/(27\cdot343)$, so $|Z|\ge cN^{2/3}$ for an absolute constant $c>0$.

By \cref{thm:transfer95}, $H_{Z,N}$ is a tripartite linear $(9,5)$-free, and hence wicket-free, $3$-graph on at most $6N$ vertices with $N|Z|\ge cN^{5/3}$ edges. Taking $N=\lfloor n/6\rfloor$ proves $\ex_9(n)=\Omega(n^{5/3})$ and $\ex_L(n,W)=\Omega(n^{5/3})$. If $\ex_9(n)=O(n^{2-\eps})$, then $\eps\le1/3$.
\end{proof}

\begin{proof}[Proof of \cref{thm:ten}]
The inequality $\ex_{10}(n)\ge\ex_9(n)$ is \cref{lem:pendant}. Let $N$ be large.

\emph{Choice of $q$ and $B$.} By the prime number theorem for arithmetic progressions, there is a prime $q\equiv1\pmod3$ with $N^{1/4}/16\le q\le N^{1/4}/8$. By Behrend's theorem~\cite{Behrend}, there is $B\subseteq[1,(q-1)/2]$ with no $3$-term progression in $\Z$ and $|B|\ge q\exp(-c\sqrt{\log q})$. If $x+z\equiv2y\pmod q$ with $x,y,z\in B$, then $x+z$ and $2y$ both lie in $[2,q-1]$, so $x+z=2y$. Hence $B$ has no $3$-term progression in $\F_q$.

\emph{Construction.} By \cref{thm:twisted}, $X=A(q,B)\subseteq\Z_q^4$ is hexagon-free, that is, $\cG$-free, and $|X|=q^2|B|$. The positive coefficients of each equation of $\cG$ sum to at most $4$. \Cref{lem:base} with $d=1$, $k=4$, $C=4$ gives a hexagon-free $Z\subseteq[(4q)^4]\subseteq[N]$ with
\[
  |Z|=q^2|B|\ge q^3e^{-c\sqrt{\log q}}\ge N^{3/4}e^{-O(\sqrt{\log N})}.
\]

\emph{Conclusion.} By \cref{thm:reduction}, $H_{Z,N}$ is $(10,6)$- and $(11,7)$-free with at most $6N$ vertices and $N|Z|\ge N^{7/4}e^{-O(\sqrt{\log N})}$ edges. Take $N=\lfloor n/6\rfloor$.
\end{proof}

\begin{proof}[Proof of \cref{cor:FR}]
The set $Z$ in the proof of \cref{thm:ten} is hexagon-free. The choices
\[
  (d_0,d_1,d_2)=(a,\,b,\,-a-b),\qquad(a,\,a,\,-2a),\qquad(0,\,a,\,-a)
\]
show that it is $A_6$-free, $A_4$-free and $AP_3$-free. The graph $H_{Z,N}$ has no triangle (\cref{prop:dictionary}) and no $3\times3$ grid (\cref{prop:hexdict}).
\end{proof}

\section{Upper bounds in the arithmetic model}\label{sec:upper}

The lower bounds come from arithmetic triple systems. This section shows three things about that model.
\begin{itemize}
\item The reduction to patterns is exact: it loses nothing in either direction (\cref{thm:exact}).
\item Over $\F_p^n$, the Gowers--Long conjecture holds for these systems for every $u$, with an explicit power saving (\cref{thm:ffmodel}).
\item Among algebraic sets, the norm graph is optimal (\cref{prop:CW}).
\end{itemize}
So the remaining gap between $5/3$ (or $7/4$) and $2$ is exactly the gap in the corresponding additive problem over the integers.

\subsection{Progressions force dense configurations}
For $A$ contained in an abelian group $\Gamma$, let $H_A$ be the arithmetic triple system with edges $e(u,s)$, where $u\in\Gamma$ and $s\in A$. When $\Gamma=\Z$ we use $H_{A,N}$ with $N$ large compared with $\max A$, so that the configurations below fit inside $[N]$ after a translation.

\begin{lemma}\label{lem:APforce}
Let $e\ge5$, and let $\Gamma$ be $\Z$ or a finite abelian group in which every non-zero element has order greater than $e/3+3$. If $A$ contains $a$, $a+d$ and $a+2d$ with $d\ne0$, then $H_A$ contains $e$ edges spanning at most $e+4$ vertices. In particular, $H_A$ contains a $(u,u-4)$-configuration for every $u\ge9$.
\end{lemma}

\begin{proof}
First take $A_0=\{0,1,2\}$ and $\Gamma=\Z$. For $m\ge3$ let
\[
  F_m=\big\{e(u,t):\ t\in\{0,1,2\},\ 0\le u\le m-1,\ u+t\le m-1,\ 1\le u+2t\le m+1\big\}.
\]
Writing $(w,k)$ for the vertex of class $k$ and value $w$, we count as follows.
\begin{itemize}
\item \emph{Edges.} For $t=0$, $1$ and $2$, the parameter $u$ ranges over $[1,m-1]$, $[0,m-2]$ and $[0,m-3]$. So $|F_m|=3m-4$.
\item \emph{Vertices.} The class-$0$ values used form $[0,m-1]$, the class-$1$ values form $[1,m-1]$, and the class-$2$ values form $[1,m+1]$. So $F_m$ spans exactly $3m$ vertices, and $F_m$ has $e=3m-4$ edges on $e+4$ vertices.
\item \emph{Deletions.} The vertex $(m+1,2)$ lies only on $e(m-3,2)$. After deleting that edge, the vertex $(m-1,0)$ lies only on $e(m-1,0)$. Deleting these two edges one at a time gives $3m-5$ edges on at most $3m-1$ vertices, and $3m-6$ edges on at most $3m-2$ vertices.
\end{itemize}
Every $e\ge5$ arises with $m=\lceil(e+4)/3\rceil$, and all values used lie in $[0,m+1]$.

For general $A$, apply $\phi(w,k)=(w_0+dw+ka,\,k)$. It sends $e(u,t)$ to $e(w_0+du,\,a+dt)$, an edge of $H_A$. It is injective on the vertices involved, because $dj\ne0$ for $1\le j\le m+1$. In $\Z$, choose $w_0$ so that all values are positive.
\end{proof}

For $e=5,6,7$ these are the configurations behind \cref{thm:exact}. The lemma says that progressions are an \emph{intrinsic} obstruction for arithmetic triple systems. Every $(u,u-4)$-free arithmetic triple system, for any $u\ge9$, has a progression-free difference set.

\begin{theorem}[Exact reduction]\label{thm:exact}
Let $\Gamma$ be $\Z$ or a finite abelian group whose order is coprime to $30$, and let $A\subseteq\Gamma$, or $A\subseteq\Z_{>0}$ with $N\ge9\max A$.
\begin{enumerate}[label=(\alph*)]
\item $H_A$ is $(9,5)$-free if and only if $A$ contains no $3$-term progression and no pentagon.
\item $H_A$ is $(10,6)$-free if and only if $A$ contains no hexagon.
\item If $H_A$ is $(11,7)$-free, then $A$ contains no $3$-term progression. If $A$ contains no hexagon, then $H_A$ is $(11,7)$-free.
\end{enumerate}
\end{theorem}

\begin{proof}
The implications from patterns to configurations are \cref{thm:transfer95,thm:reduction}. Their proofs use only \cref{lem:basic}, the cycle identity and the closure lemma, so they hold verbatim in $\Gamma$. A $3$-term progression gives all three kinds of configuration by \cref{lem:APforce}. This proves~(c), and the progression parts of~(a) and~(b), since a hexagon with some $d_j=0$ contains a progression.

\emph{Pentagons.} Suppose that $A$ has no $3$-term progression and that $y$ is a non-constant solution of $\Sigma_1$ in $A^5$; the case of $\Sigma_2$ is symmetric. Assign the classes of the proof of \cref{prop:dictionary}(b) with $\eps=1$. The cycle space of the wicket is spanned by the two $4$-cycles used there, so the incidence equations $u_{R_i}+\kappa s_{R_i}=u_{C_j}+\kappa s_{C_j}$ are solvable. After a translation, all values lie in range.

We claim that the five edges $R_1,R_2,R_3,C_1,C_2$ obtained in this way are distinct. If $R_i=C_j$, then $s_{R_i}=s_{C_j}$. If $R_i=R_{i'}$ with $i\ne i'$, this edge contains the vertices $P_{i1}$ and $P_{i'1}$ of $C_1$. These have different classes, so by linearity the edge equals $C_1$, and again $s_{R_i}=s_{C_1}$. The case $C_1=C_2$ is the same, using $P_{11}$ and $P_{12}$. So two edges coincide only if $y_i=y_j$ for some $i\le3<j$. By \cref{lem:pentagon} this forces $d_1=0$, $d_0=0$ or $d_0+d_1=0$. Each of these exhibits a $3$-term progression in $A$, for example $c-d_1,c,c+d_1$ when $d_0=0$. This is excluded. Hence there are five distinct edges on at most nine vertices.

\emph{Hexagons.} The argument is the same, with the grid realisation in the remark after \cref{prop:hexdict}. A coincidence forces $s_i=t_j$, that is, $c-d_a=c+d_b$ for some $a,b$. If $a=b$ this gives $d_a=0$; otherwise it gives $d_a+d_b=0$, and then the third $d$ vanishes. In either case $A$ contains $c-x,c,c+x$ with $x\ne0$, which is excluded.
\end{proof}

So for $u\in\{9,10\}$, the largest $(u,u-4)$-free arithmetic triple systems are \emph{exactly} the systems $H_{A,N}$ with $A$ free of progressions and pentagons (for $u=9$) or of hexagons (for $u=10$). Combined with \cref{cor:GLimplies}, the Gowers--Long conjecture restricted to arithmetic triple systems is \emph{equivalent} to a power saving for these additive problems. The constructions of this paper are therefore best possible within the model unless the additive problems admit sets of exponent above $2/3$ or $3/4$.

\subsection{The finite-field model}
For an odd prime $p$, let
\[
  \Gamma_p=\min_{0<t<1}\frac{1-t^p}{(1-t)\,t^{(p-1)/3}}<p,\qquad \lambda_p=\frac{\log\Gamma_p}{\log p}<1 .
\]
For example $\lambda_7=0.934\ldots$ and $\lambda_{13}=0.942\ldots$. By the theorem of Ellenberg and Gijswijt~\cite{EG}, every subset of $\F_p^n$ without a non-trivial $3$-term progression has at most $3\Gamma_p^n$ elements.

\begin{theorem}\label{thm:ffmodel}
Let $p$ be an odd prime and $A\subseteq\F_p^n$. Let $H_A$ be the arithmetic triple system over $\F_p^n$, with $3p^n$ vertices and $p^n|A|$ edges.
\begin{enumerate}[label=(\alph*)]
\item Let $u\ge9$ and $p>u/3+3$. If $H_A$ is $(u,u-4)$-free, then $|A|\le3\Gamma_p^n$. Hence $e(H_A)\le3\,|V(H_A)|^{1+\lambda_p}$.
\item If $p\equiv1\pmod3$ and $3\mid n$, then $A=V_p^{\,n/3}\subseteq(\F_p^3)^{n/3}$ gives a $(9,5)$-, $(10,6)$- and $(11,7)$-free $H_A$ with $|A|=p^{2n/3}$, so $e(H_A)=p^{5n/3}$.
\end{enumerate}
In particular, \cref{conj:GL} holds for \emph{every} $u$ for arithmetic triple systems over $\F_p^n$ with $p>u/3+3$. For $u\in\{9,10,11\}$ and $p\equiv1\pmod3$, the optimal exponent lies in $[5/3,\,1+\lambda_p]$.
\end{theorem}

\begin{proof}
(a) By \cref{lem:APforce}, $A$ has no $3$-term progression, and the Ellenberg--Gijswijt bound applies. Then $e(H_A)=p^n|A|\le3(p^n)^{1+\lambda_p}$.

(b) A solution of a system in a product set is a tuple of solutions in the factors, one in each coordinate block. So the product of pentagon-free and progression-free sets is again pentagon-free and progression-free. Now apply \cref{thm:exact}(a)--(c), noting that pentagon-free sets are hexagon-free.
\end{proof}

The difference between the two models is the progression. Over $\F_p^n$, progression-free sets are exponentially small, and \cref{thm:exact} forces progression-freeness. Over $\Z$, Behrend's sets have density $N^{-o(1)}$, so the question becomes whether pentagons or hexagons can also be avoided at density $N^{-o(1)}$. That is exactly the integer form of the question left open in \cref{sec:open}.

\section{Abelian nets: triangles and grids}\label{sec:nets}

This section isolates what the F\"uredi--Ruszink\'o problem becomes inside the class of constructions used here and in~\cite{FR}.

Let $\Gamma$ be an abelian group. The \emph{$3$-net} $\mathrm{Net}(\Gamma)$ is the tripartite $3$-graph with classes $\Gamma\times\{0\}$, $\Gamma\times\{1\}$, $\Gamma\times\{2\}$, whose edges are the triples $\{(x_0,0),(x_1,1),(x_2,2)\}$ with $x_0+x_1+x_2=0$. Two vertices of different classes lie on exactly one edge, so every subgraph of $\mathrm{Net}(\Gamma)$ is linear. We call such subgraphs \emph{abelian subnets}.

Arithmetic triple systems are abelian subnets. Let $\Gamma=\Z$, or let $\Gamma$ be abelian of odd order. The map $(w,k)\mapsto(\omega_kw,k)$, with $(\omega_0,\omega_1,\omega_2)=(1,-2,1)$, is injective on each class. By~\eqref{eq:weight} it sends every edge $e(u,s)$ to an edge of $\mathrm{Net}(\Gamma)$. The graphs of F\"uredi and Ruszink\'o for $r=3$ are arithmetic triple systems modulo a prime, so they are abelian subnets too.

\begin{theorem}\label{thm:nets}
Let $H$ be an abelian subnet.
\begin{enumerate}[label=(\alph*)]
\item $H$ contains no copy of $W^+$.
\item If $H$ has no triangle, then $H$ is grid-free if and only if it is $(10,6)$-free. In that case it is also $(11,7)$-free.
\end{enumerate}
\end{theorem}

\begin{proof}
(a) Take a wicket in $H$ and let $x_{ij}$ be the group element of its vertex $P_{ij}$. As in the proof of \cref{lem:closure}, the classes of the free ends are distinct. Each row satisfies $\sum_jx_{ij}=0$, and so do the first two columns. Summing over all nine entries shows that $x_{13}+x_{23}+x_{33}=0$. An edge of $\mathrm{Net}(\Gamma)$ through two free ends has its third vertex in the class of the remaining free end, and its value is forced by the same equation. So that third vertex is the remaining free end, and $W^+$ cannot occur.

(b) The grid has six edges on nine vertices, so $(10,6)$-freeness implies grid-freeness. Conversely, a $(10,6)$-configuration in a triangle-free $H$ is the grid or $W^+$ by \cref{lem:class106}, and $W^+$ is excluded by~(a). The last claim follows from \cref{lem:pendant}.
\end{proof}

Both parts fail for general linear $3$-graphs. $W^+$ itself is triangle-free and grid-free, and it is a $(10,6)$-configuration.

Write $\ex_{\mathrm{net}}(n;\cF)$ for the largest number of edges of an $\cF$-free abelian subnet on $n$ vertices. Let $T$ denote the triangle and $G$ the $3\times3$ grid.

\begin{corollary}\label{cor:nets}
For every $n$,
\[
  \ex_{\mathrm{net}}(n;T,G)=\ex_{\mathrm{net}}\big(n;T,(10,6)\big)=\ex_{\mathrm{net}}\big(n;T,(10,6),(11,7)\big),
\]
and
\[
  n^{7/4}e^{-O(\sqrt{\log n})}\ \le\ \ex_{\mathrm{net}}(n;T,G)\ \le\ \ex_L(n;T,G)=o(n^2).
\]
If \cref{conj:GL} holds for $u=10$ with exponent $\eps$, then $\ex_{\mathrm{net}}(n;T,G)=O(n^{2-\eps})$.
\end{corollary}

\begin{proof}
The equalities are \cref{thm:nets}(b). The lower bound is the graph $H_{Z,N}$ from the proof of \cref{thm:ten}, which is an abelian subnet. The upper bound $o(n^2)$ is the Ruzsa--Szemer\'edi theorem. The last statement holds because $\{T,G\}$-free abelian subnets are $(10,6)$-free.
\end{proof}

Within abelian nets, then, the F\"uredi--Ruszink\'o problem for $r=3$ and the triangle-free case of the Gowers--Long problem for $u=10$ are literally the same problem. In particular, the exponent $7/4$ of \cref{cor:FR} cannot be improved for abelian subnets without improving \cref{thm:ten}. Conversely, any improvement of \cref{thm:ten} by a triangle-free abelian subnet improves \cref{cor:FR}.

The comparison with grid-free constructions should be stated carefully. Grid-free linear $3$-graphs with $\Theta(n^2)$ edges exist. Gishboliner and Shapira~\cite{GS} obtained $(1/16-o(1))n^2$ edges, Solymosi~\cite{Sol2} obtained $(1/12-o(1))n^2$, and Pohoata~\cite{Poh} obtained $\Theta_r(n^2)$ for every uniformity $r\ge3$. Triangle-free linear $3$-graphs with $n^{2-o(1)}$ edges also exist~\cite{RS}. Every linear $3$-graph with $cn^2$ edges contains a triangle, and by the triangle removal lemma it cannot be made triangle-free by deleting $o(n^2)$ edges. So dense grid-free constructions carry many triangles. The content of \cref{cor:FR} is the \emph{simultaneous} avoidance of both, with a power-type exponent $7/4$ where deletion gives $1.6$.

Non-abelian nets behave differently. For the $3$-net of a non-abelian group, with edges $x_0x_1x_2=1$, the closure argument of \cref{thm:nets}(a) fails, because the Thomsen closure condition characterises abelian groups among group nets. Indeed $W^+$ occurs: a direct check finds wickets in the $3$-net of the symmetric group $S_3$ whose free ends span an edge with a new third vertex. So the F\"uredi--Ruszink\'o problem in non-abelian nets is not covered by \cref{thm:nets} (\cref{sec:open}).

\section{A general criterion}\label{sec:criterion}

This section explains which forbidden configurations norm-type constructions avoid, and what exponent they give. The answer is a test on quadratic forms. It recovers \cref{thm:normgraph,thm:twisted}, and it explains why the method stops where it does.

\subsection{Transfer for arbitrary configurations}
Let $F$ be a connected linear $3$-graph with edges $f_1,\dots,f_e$. A copy of $F$ in $H_{A,N}$ assigns a class to each vertex. This gives a colouring $\kappa$ in which every edge is rainbow, and a pair $(u_r,s_r)$ to each edge. Eliminating the $u_r$ from the incidence equations gives a system $\Sigma_{F,\kappa}$ in $(s_1,\dots,s_e)$ with zero row sums. Its equations are the cycle identities of \cref{lem:cycle}. If $F$ has at least two edges, the solution coming from a copy is non-constant by \cref{lem:basic}.

Call a connected $F'\subseteq F$ with at least two edges a \emph{witness} for $(F,\kappa)$ if $A$ is free of $\Sigma_{F',\kappa|F'}$. A copy of $F$ with colouring $\kappa$ contains a copy of $F'$ with colouring $\kappa|F'$.

\begin{lemma}\label{lem:transfer}
If every colouring $\kappa$ of every $F\in\cF$ has a witness, then $H_{A,N}$ contains no member of $\cF$.
\end{lemma}

\Cref{prop:dictionary,prop:hexdict} are the cases $F=$ triangle, wicket and grid. A configuration with a \emph{dangling} edge, one meeting the other edges in at most one vertex, never serves as its own witness: the difference of a dangling edge occurs in no cycle identity, so it can be varied alone.

\subsection{Shapes}
Let $k$ be a field of characteristic not $2$, and let $\Sigma$ be a system in $E$ variables. Its solution space $\mathrm{Sol}_k(\Sigma)\subseteq k^E$ contains the all-ones vector $\mathbf 1$. Choose a basis $\mathbf 1,b^1,\dots,b^m$ and put
\[
  p_r=(b^1_r,\dots,b^m_r)\in k^m\qquad(1\le r\le E).
\]
The tuple $P=P_k(\Sigma)=(p_1,\dots,p_E)$ is the \emph{shape} of $\Sigma$. Another basis changes $P$ by an affine automorphism of $k^m$. Since $\mathbf 1,b^1,\dots,b^m$ are independent, the points $p_r$ affinely span $k^m$.

For example, the pentagon system $\Sigma_1$ has shape $\{(0,-1),(-1,0),(1,1),(1,0),(0,1)\}$, read off from \cref{lem:pentagon}. The hexagon system $\cG$ has the six points $\pm(1,0),\pm(0,1),\pm(1,1)$. The progression system $\Pi$ has the three points $0,1,2$ on a line.

\begin{lemma}\label{lem:param}
Let $V$ be a $k$-vector space. The solutions of $\Sigma$ in $V^E$ are exactly the tuples
\[
  y_r=c+\sum_{i=1}^m p_{r,i}\,d_i\qquad(c,d_1,\dots,d_m\in V),
\]
with $c$ and the $d_i$ uniquely determined. The tuple is constant if and only if all $d_i=0$.
\end{lemma}

\begin{proof}
The solution space in $V^E$ is $\mathrm{Sol}_k(\Sigma)\otimes_kV$.
\end{proof}

Let $W_P(k)$ be the space of quadratic forms $Q$ on $k^m$ whose restriction to $P$ agrees with an affine function. That is, there are $a\in k$ and a linear $\beta$ with $Q(p_r)=a+\beta(p_r)$ for all $r$. Geometrically, $Q\in W_P(k)\setminus\{0\}$ means that $P$ lies on the quadric $Q=a+\beta$ with quadratic part $Q$.

\subsection{The norm criterion}
Let $q$ be odd. A quadratic form $Q$ on $\F_q^m$ is of \emph{norm type} if $Q=N\circ L$ for some non-zero $\F_q$-linear $L\colon\F_q^m\to\K$.

\begin{lemma}\label{lem:normtype}
A quadratic form over $\F_q$ is of norm type if and only if it has rank $1$, or rank $2$ and is anisotropic on a complement of its radical. Equivalently, it is non-zero and its zero set is its radical.
\end{lemma}

\begin{proof}
If $L$ has rank $1$, then $L=\lambda\ell$ with $\ell$ a linear form, and $N\circ L=N(\lambda)\ell^2$ has rank $1$. If $L$ has rank $2$, then $N\circ L$ is the anisotropic form $N$ pulled back along a surjection, so it has rank $2$ and is anisotropic.

Conversely, $a\ell^2=N(\lambda\ell)$ whenever $N(\lambda)=a$, and $N$ maps $\K^\times$ onto $\F_q^\times$. A rank-$2$ anisotropic form is $Q'\circ\pi$ with $\pi$ a surjection onto $\F_q^2$ and $Q'$ an anisotropic binary form. Anisotropic binary forms over $\F_q$ are similar to $N$, so $Q'=aN\circ\phi$ for a linear isomorphism $\phi\colon\F_q^2\to\K$. Then $Q'=N\circ(\lambda\phi)$ with $N(\lambda)=a$.

For the last statement, write $Q=\bar Q\circ\pi$ with $\bar Q$ non-degenerate of rank $r$. The zero set of $Q$ is the radical $\ker\pi$ exactly when $\bar Q$ is anisotropic. This holds for $r=1$, fails for $r\ge3$ by the Chevalley--Warning theorem, and for $r=2$ is the anisotropic case.
\end{proof}

\begin{theorem}[Norm criterion]\label{thm:criterion}
Let $q$ be odd and let $P=P_{\F_q}(\Sigma)$. Then $V_q$ contains a non-constant solution of $\Sigma$ if and only if $W_P(\F_q)$ contains a form of norm type.
\end{theorem}

\begin{proof}
Apply \cref{lem:param} with $V=\K\times\F_q$, writing $c=(\gamma,t)$ and $d_i=(\delta_i,\tau_i)$. Put $L(x)=\sum_ix_i\delta_i$ and $\tau(x)=\sum_ix_i\tau_i$. By~\eqref{eq:polar}, the tuple lies in $V_q$ if and only if
\begin{equation}\label{eq:crit}
  t+\tau(p_r)=N\big(\gamma+L(p_r)\big)=N(\gamma)+\Tr\big(\gamma\,\overline{L(p_r)}\big)+N\big(L(p_r)\big)\qquad\text{for all $r$.}
\end{equation}

Suppose that~\eqref{eq:crit} holds and the solution is non-constant. Then $N\circ L$ agrees on $P$ with the affine function $t-N(\gamma)+\tau-\Tr(\gamma\overline{L(\cdot)})$, so $N\circ L\in W_P(\F_q)$. If $L=0$, then $\tau(p_r)=N(\gamma)-t$ is constant on $P$. Since $P$ affinely spans, this gives $\tau=0$, and the solution is constant. Hence $L\ne0$, and $N\circ L$ is of norm type.

Conversely, let $N\circ L\in W_P(\F_q)$ be of norm type, with $N(L(p_r))=a+\beta(p_r)$. Take $\gamma=0$, $t=a$ and $\tau=\beta$. Then~\eqref{eq:crit} holds. The solution is non-constant because $L\ne0$, so some $\delta_i\ne0$.
\end{proof}

For the pentagon, $W_P$ is spanned by $x^2-xy+y^2$. The five points lie on the single conic $x^2-xy+y^2=1$. This form is anisotropic exactly when $-3$ is a non-square, that is, when $q\equiv2\pmod3$. So \cref{thm:criterion} recovers \cref{thm:normgraph} and explains the congruence. The six hexagon points lie on the same conic.

\begin{corollary}[Planar shapes]\label{cor:conic}
Let $m=2$, so that $P$ is a planar configuration. Then $V_q$ is $\Sigma$-free if and only if every conic through all points of $P$ has a quadratic part that is non-degenerate and isotropic. In particular:
\begin{enumerate}[label=(\alph*)]
\item if $P$ lies on no conic, $V_q$ is $\Sigma$-free;
\item if $P$ lies on a unique conic, and its quadratic part $Q_0$ has rank $2$, then $V_q$ is $\Sigma$-free if and only if $-\det Q_0$ is a non-zero square in $\F_q$;
\item if the quadratic parts of the conics through $P$ span a space of dimension at least $2$, then $V_q$ is not $\Sigma$-free.
\end{enumerate}
\end{corollary}

\begin{proof}
Parts (a) and (b) restate \cref{thm:criterion,lem:normtype}. For (c), let $Q_1,Q_2\in W_P$ be independent. The discriminant $D(s,t)=\det(sQ_1+tQ_2)$ is a binary quadratic form in $(s,t)$.
\begin{itemize}
\item If $D\equiv0$, every non-zero member of the pencil has rank $1$.
\item If $D$ is non-degenerate, it represents every element of $\F_q^\times$, so some member has $-D$ a non-square and is anisotropic.
\item If $D$ is degenerate and non-zero, it vanishes on a line, and the corresponding member has rank $1$.
\end{itemize}
In every case $W_P$ contains a form of norm type.
\end{proof}

For an integer system, the shape and $W_P$ can be computed over $\Q$. For all but finitely many primes $p$, they reduce to the shape and $W_P$ over $\F_p$. This gives a test that is independent of $q$.

\begin{corollary}\label{cor:rational}
Let $\cS$ be a finite family of integer systems. Suppose that for each $\Sigma\in\cS$ the space $W_{P}(\Q)$ is $0$, or is spanned by one form $Q_\Sigma$ of rank at least $3$, or by one form of rank $2$ with $\Delta_\Sigma=-\det Q_\Sigma\in\Q^\times$. Then there are infinitely many primes $q$ for which $V_q$ is $\cS$-free. Consequently $\gamma(\cS)\ge2/3$, and if every colouring of every $F\in\cF$ has a witness whose system lies in $\cS$, then $\ex(n,\cF)=\Omega(n^{5/3})$ for tripartite linear $\cF$-free $3$-graphs.
\end{corollary}

\begin{proof}
For $q$ outside a finite set, the reductions behave as stated and the ranks are preserved. By \cref{thm:criterion,lem:normtype}, $V_q$ is $\Sigma$-free if $W_P=0$ or $Q_\Sigma$ has rank at least $3$. In the rank-$2$ case it is $\Sigma$-free if $\Delta_\Sigma$ is a non-zero square mod $q$. By quadratic reciprocity, every $\Delta_\Sigma$ is a square modulo every prime $q\equiv1\pmod{8D}$, where $D$ is the product of the numerators and denominators of the $\Delta_\Sigma$. There are infinitely many such primes. Fix one, and finish with \cref{lem:base,lem:transfer} exactly as in the proof of \cref{thm:nine}.
\end{proof}

\subsection{The sphere criterion and the dichotomy}
Behrend's sphere construction obeys the real analogue of \cref{thm:criterion}. In it, the anisotropic forms of rank at most $2$ are replaced by positive semidefinite forms of any rank. The argument is standard and in the spirit of Ruzsa~\cite{Ruzsa} and Shapira~\cite{Shapira}; Shapira's theorem for systems is the case $W_P=0$. We record it to make the comparison exact.

For $S\in W_P(k)$, write $S(p_r)=a_S+b_S(p_r)$ with $a_S\in k$ and $b_S$ linear. These are unique, because $P$ affinely spans. Call $S$ \emph{sphere-compatible} if $S$ is non-zero and positive semidefinite, and $b_S$ vanishes on the radical of $S$.

\begin{theorem}[Sphere criterion]\label{thm:sphere-crit}
Let $\Sigma$ be an integer system with rational shape $P$. The following are equivalent.
\begin{enumerate}[label=(\roman*)]
\item For some $k$ and $R$, the lattice sphere $\{x\in\Z^k:|x|^2=R\}$ contains a non-constant solution of $\Sigma$.
\item $W_P(\Q)$ contains a sphere-compatible form.
\end{enumerate}
If (ii) fails for every member of a finite family $\cS$, then there are $\cS$-free sets $A\subseteq[N]$ with $|A|\ge N\exp(-O(\sqrt{\log N}))$.
\end{theorem}

\begin{proof}
(i)$\Rightarrow$(ii). By \cref{lem:param} over $\Q$, write the solution as $y_r=c+L(p_r)$ with $c\in\Q^k$ and $L\colon\Q^m\to\Q^k$ linear, and $L\ne0$. Let $M=L^{\mathsf T}L$ and $S(x)=|L(x)|^2=x^{\mathsf T}Mx$. From
\[
  |y_r|^2=|c|^2+2\langle c,L(p_r)\rangle+|L(p_r)|^2=R
\]
we get $S\in W_P(\Q)$, with $b_S(x)=-2\langle L^{\mathsf T}c,x\rangle$. The radical of $S$ is $\ker M=\ker L$, on which $b_S$ vanishes. And $S\ne0$ because $L\ne0$.

(ii)$\Rightarrow$(i). Diagonalise $S$ over $\Q$ and write each positive coefficient as a sum of four rational squares. This gives $S=|L(\cdot)|^2$ for a rational linear map $L$, with $\ker L$ the radical of $S$. Since $b_S$ vanishes on $\ker L$, there is $c$ with $-2L^{\mathsf T}c=b_S$. Then $|c+L(p_r)|^2=|c|^2+a_S$ for all $r$, and the solution is non-constant because $L\ne0$. Clearing denominators puts it on a lattice sphere.

For the density statement, let $C$ bound the positive coefficient sums in $\cS$. For integers $d$ and $k$, the sphere $\{x\in\{0,\dots,d-1\}^k:|x|^2=R\}$ has at least $d^{k-2}/k$ points for a suitable $R$. Map $x\mapsto\sum_ix_i(Cd)^{i-1}$. As in \cref{lem:base}, a solution in the image has no carries, so it comes from a solution on the sphere. This is impossible by (i)$\Rightarrow$(ii). The usual choice $k\asymp\sqrt{\log N}$ gives the bound.
\end{proof}

In particular, if $W_P(\R)$ contains no non-zero positive semidefinite form, then Behrend's construction works. The refinement, that $b_S$ must vanish on the radical, matters only for degenerate $S$, and it decides the parabolic case of \cref{thm:planar} below. Both criteria now have the same shape. A solution in the norm graph exists if and only if $W_P$ contains a non-zero form whose zero set is its radical (\cref{lem:normtype}). A solution on a sphere exists if and only if $W_P$ contains a positive semidefinite form whose affine part vanishes on its radical.

The two criteria are parallel. A solution on a sphere forces a positive semidefinite form into $W_P(\Q)$. A solution in the norm graph forces a form of norm type into $W_P(\F_q)$. The pentagon and hexagon separate them. Their space $W_P$ is spanned by the positive definite form $x^2-xy+y^2$, which defeats spheres (this is \cref{prop:sphere}). Over $\F_q$ with $q\equiv1\pmod 3$ the same form is split, so it is not of norm type. Over $\R$ a positive semidefinite form may have any rank, and spheres of growing dimension see all of them. Over $\F_q$ only forms of rank at most $2$ can be anisotropic, so the norm graph sees only those. That is the source of both the gain over spheres and the loss of density, from rate $1$ to rate $2/3$.

\begin{example}\label{ex:F8}
Let $F_8$ be the configuration
\[
  \{0,1,2\},\{0,3,4\},\{0,5,6\},\{1,7,8\},\{2,9,10\},\{7,11,12\},\{3,8,9\},\{5,10,11\}
\]
with $13$ vertices and $8$ edges. It is triangle-free, has no dangling edge, and contains a wicket. Each of its colourings gives a system whose $W_P(\Q)$ is spanned by two forms in which some variable $x_j$ has zero square coefficient. In each case, the coefficients of the cross terms $x_jx_l$ then force every positive semidefinite member to vanish. By \cref{thm:sphere-crit}, $\ex(n,F_8)\ge n^{2-O(1/\sqrt{\log n})}$, whereas the deletion bound for $F_8$ is $n^{11/7}$.
\end{example}

\subsection{Planar patterns}\label{sec:planar}
The criteria apply to any linear pattern, not only to those coming from hypergraphs. The simplest class beyond progressions is the class of planar patterns. Let $P=(p_1,\dots,p_E)$ be a finite sequence of points of $\Z^2$ that affinely spans the plane. A set $A$ contains a \emph{copy} of $P$ if $A$ contains $c+L(p_1),\dots,c+L(p_E)$ for some $c$ and some non-zero linear map $L$ from $\Z^2$ to the ambient group. Let $r_P(N)$ be the largest size of a subset of $[N]$ with no copy of $P$. The pentagon and the hexagon are planar patterns, and so are, for example, the twelve lattice points on the circle $x^2+y^2=25$.

Let $\Sigma_P$ be an integer system whose rational solution space is spanned by $\mathbf 1$ and the two coordinate vectors of $P$, so that $P$ is its shape. Every copy of $P$ is a non-constant solution of $\Sigma_P$. Over a field the converse holds; over $\Z$ a non-constant solution is a copy with rational $c$ and $L$, which is a copy whenever the differences $p_r-p_1$ generate $\Z^2$. Constructions avoiding all non-constant solutions therefore avoid copies, and \cref{thm:criterion,thm:sphere-crit} apply directly. A conic through $P$ has \emph{elliptic}, \emph{hyperbolic} or \emph{parabolic} type according as its quadratic part is definite, indefinite of rank $2$, or of rank $1$.

\begin{theorem}[Planar patterns]\label{thm:planar}
Let $P\subseteq\Z^2$ affinely span the plane, and suppose that $P$ lies on at most one conic.
\begin{enumerate}[label=(\alph*)]
\item If $P$ lies on no conic, or its conic is of hyperbolic type (including a pair of intersecting lines), or its conic is a non-degenerate parabola, then $r_P(N)\ge N\exp(-O(\sqrt{\log N}))$.
\item If the conic $C$ is of elliptic type, then $r_P(N)=\Omega(N^{2/3})$. More precisely, outside a finite set of primes, $V_q$ avoids $P$ if and only if $-\det Q_C$ is a square mod $q$, which happens for a set of primes of density at least $1/2$. On the other hand, some lattice sphere contains a copy of $P$.
\item If the conic is a pair of parallel lines, then $r_P(N)=O(1)$.
\end{enumerate}
If $P$ lies on two conics with independent quadratic parts, then no $V_q$ avoids $P$.
\end{theorem}

\begin{proof}
Let $Q_0$ span $W_P(\Q)$ when $P$ lies on a conic, with $Q_0(p)=a_0+b_0(p)$ on $P$.

(a) If $W_P=0$ there is nothing to check in \cref{thm:sphere-crit}. If $Q_0$ is indefinite of rank $2$, no non-zero multiple is semidefinite. If $Q_0=\ell^2$ has rank $1$, its radical is $\ker\ell$. A multiple $\lambda\ell^2$ with $\lambda>0$ is sphere-compatible exactly when $b_0$ vanishes on $\ker\ell$, that is, $b_0=\mu\ell$. Then the conic $\ell^2-\mu\ell-a_0=0$ is a pair of parallel lines (or a double line, impossible since $P$ spans). So for a non-degenerate parabola, $W_P(\Q)$ contains no sphere-compatible form, and \cref{thm:sphere-crit} applies.

(b) $Q_0$ is definite of rank $2$, so $\lambda Q_0$ is sphere-compatible for the sign of $\lambda$ that makes it positive. The radical is $0$. So some lattice sphere contains a copy, by \cref{thm:sphere-crit}. The statement about $V_q$ is \cref{cor:conic}(b). The admissible primes include all $q\equiv1\pmod{8D}$, as in \cref{cor:rational}, and form a union of residue classes of density at least $1/2$. Then \cref{lem:base} gives $r_P(N)=\Omega(N^{2/3})$.

(c) If $\ell(P)=\{\alpha,\alpha'\}$ with $\ell$ primitive and integral, then for any $x\ne y$ in $A$ with $(\alpha'-\alpha)\mid(y-x)$, the map $c+\ell(\cdot)\delta$ with $\delta=(y-x)/(\alpha'-\alpha)$ gives a copy with values $x,y$. So $|A|\le|\alpha'-\alpha|$.

The last statement is \cref{cor:conic}(c).
\end{proof}

So among planar patterns on at most one conic, Behrend's method fails only for ellipses, apart from the trivial case of parallel lines, and for ellipses norm graphs give exponent $2/3$.

\emph{Comparison with deletion.} For a pattern with $E$ points, random deletion gives at most $N^{1-2/(E-1)}$, since there are about $N^3$ copies. For $E=5$ and $E=6$ this is $N^{1/2}$ and $N^{3/5}$, so \cref{thm:planar}(b) improves on it. Every five points in general position on an ellipse form such a pattern, so there are infinitely many affinely inequivalent examples. Examples include any five lattice points on a circle, avoided by $V_q$ for $q\equiv1\pmod4$, and the pentagon and hexagon, which lie on $x^2-xy+y^2=1$. For $E\ge7$, deletion already reaches $N^{2/3}$ or more. There the theorem is a statement about which algebraic constructions can work, not a new record.

The failure of spheres for elliptic patterns is not an artefact of degree $2$; see \cref{sec:symmetric}.

Parabolas are the instructive contrast. Every graph of a quadratic map contains copies of a parabolic pattern, because $\ell^2\in W_P$ lets one take $L=\ell\,\delta$ for any $\delta$ in the proof of \cref{thm:criterion}. Yet spheres avoid them, because the affine part of $\ell^2$ does not vanish on $\ker\ell$. The two criteria thus single out complementary classes of planar patterns. We checked the norm statements against brute force in $V_q$ for $q\in\{5,7,11,13,17,19,29,37\}$, on the twelve lattice points of $x^2+y^2=25$, on five of them, on six points of a parabola and on six points of the hyperbola $xy=6$.

\subsection{Beyond spheres: symmetric invariants}\label{sec:symmetric}
Behrend-type constructions take the digit vectors $x\in\{0,\dots,d-1\}^k$ on one level set of an invariant $F$, and lift them by the carry-free digit map.
\begin{itemize}
\item For Behrend, $F(x)=|x|^2$.
\item Shapira's constructions for systems~\cite{Shapira} also use $F(x)=|x|^2$. His non-degeneracy condition, that the parametric points of the system lie on no quadric, is the case $W_P=0$ of \cref{thm:sphere-crit}.
\item Natural variants fix one or several power sums $\sum_ix_i^{j}$, or a sum $\sum_i\varphi(x_i)$ for a strictly convex $\varphi$.
\end{itemize}
All of these invariants are symmetric in the coordinates. The next result shows that, for elliptic patterns, no such invariant of bounded degree helps. For orbit patterns such as the hexagon and the pentagon, no symmetric invariant helps at all.

\begin{theorem}[Symmetric invariants]\label{thm:symmetric}
Let $P\subseteq\Z^2$ lie on an ellipse $C$, so that $Q_C(p-o)=r$ on $P$ for a positive definite rational form $Q_C$ and a rational centre $o$.
\begin{enumerate}[label=(\alph*)]
\item For every $D\ge1$ there are $k$ and a copy $y(p)=c+L(p)$ of $P$ in $\Z^k$ on which every symmetric polynomial of degree at most $D$ in the $k$ coordinates is constant.
\item Suppose $P$ is contained in one orbit of a finite group $G$ of rational affine maps $g(p)=o+A_g(p-o)$. Then for every non-zero $u\in\Q^2$ and every $c_0$, the vectors
\[
  y(p)=\big(c_0+\langle u,A_g(p-o)\rangle\big)_{g\in G}\in\Q^{G}
\]
form a copy of $P$, and any two of them are permutations of each other.
\end{enumerate}
\end{theorem}

\begin{proof}
(a) Let $Q^*$ be the dual form, choose a rational $s$ such that the conic $E_s=\{v:Q^*(v)=s\}$ has a rational point, and let $\mu$ be the normalised arc-length measure of $E_s$ pulled back from the uniform measure on a circle. By rotation invariance, for every $m$,
\[
  \int\langle v,x\rangle^{2m}\,d\mu(v)=\beta_m\,s^m\,Q_C(x)^m,\qquad \beta_m=\frac{(2m)!}{4^m(m!)^2}\in\Q_{>0}.
\]
Put $M=\lfloor D/2\rfloor$ and $\Phi(v)=(\langle v,x\rangle^2,\dots,\langle v,x\rangle^{2M})$, a point in a finite-dimensional space of tuples of binary forms. The rational vector $t=(\beta_ms^mQ_C^m)_{m\le M}$ equals $\int\Phi\,d\mu$. Since $\mu$ has full support on $E_s$, the vector $t$ lies in the relative interior of the cone spanned by $\Phi(E_s)$. Rational points are dense on $E_s$, so $t$ is in the relative interior of the cone spanned by $\Phi(v_1),\dots,\Phi(v_n)$ for finitely many rational $v_j\in E_s$. A rational polyhedron with non-empty relative interior has rational points there, so $t=\sum_jw_j\Phi(v_j)$ with rational $w_j>0$. Clearing denominators gives positive integers $n_j$ and $\kappa_m\in\Q_{>0}$ with
\[
  \sum_jn_j\langle v_j,x\rangle^{2m}=\kappa_mQ_C(x)^m\qquad(1\le m\le M).
\]
Now take $n_j$ coordinates equal to $c_0+\langle v_j,p-o\rangle$ and $n_j$ equal to $c_0-\langle v_j,p-o\rangle$, for each $j$. For $e\le D$, the power sum $\sum_iy_i(p)^e$ expands into the sums $\sum_jn_j\big(\langle v_j,p-o\rangle^t+(-\langle v_j,p-o\rangle)^t\big)$ with $t\le e$. These vanish for odd $t$ and equal $2\kappa_{t/2}r^{t/2}$ for even $t$. So all power sums of degree at most $D$ are constant on $P$. By Newton's identities, every symmetric polynomial of degree at most $D$ is a polynomial in these power sums. Finally, scale to integers and take $c_0$ large. The copy is non-constant because $L\ne0$ and $P$ spans.

(b) For $h\in G$ we have $y_g(h(p))=c_0+\langle u,A_gA_h(p-o)\rangle=y_{gh}(p)$, so $y(h(p))$ is $y(p)$ with its coordinates permuted. The map $p\mapsto y(p)$ is affine and non-constant, so it is a copy.
\end{proof}

For example, with $Q_C=x^2+y^2$ and $D=5$, the directions $\pm(1,0),\pm(0,1)$ with multiplicity $4$ and $\pm(1,1),\pm(1,-1)$ with multiplicity $1$ suffice. Then $\sum_i y_i^{e}$ is constant on any set of lattice points of a circle for all $e\le5$.

\begin{corollary}\label{cor:symmetric}
Let $\cF$ be a family of symmetric functions on $\Z^k$.
\begin{enumerate}[label=(\alph*)]
\item If $P$ is elliptic and every $F\in\cF$ is a polynomial of degree at most $D$, then for suitable $k$ some common level set of $\cF$ contains a copy of $P$. This covers spheres, sums of $2d$-th powers, several power sums at once, and convex polynomials $\varphi$.
\item Let $\rho=\left(\begin{smallmatrix}1&-1\\1&0\end{smallmatrix}\right)$. The hexagon $\pm(1,0),\pm(0,1),\pm(1,1)$ is the $\langle\rho\rangle$-orbit of $(1,0)$. Hence every permutation-invariant set $S\subseteq\Z^k$ containing a point with six coordinates of the form $c_0\pm a,\ c_0\pm b,\ c_0\pm(a+b)$, with $(a,b)\ne(0,0)$, contains a copy of the hexagon, and so of the pentagon. This holds for level sets of arbitrary symmetric $F$, of any degree, including $\sum_i\varphi(x_i)$ for every function $\varphi$.
\end{enumerate}
\end{corollary}

\begin{proof}
(a) is \cref{thm:symmetric}(a). For (b), the vectors of \cref{thm:symmetric}(b) with $u=(a,b)$ have coordinates $c_0+\{a,\,a+b,\,b,\,-a,\,-a-b,\,-b\}$. Place them in the six given positions and keep the other coordinates fixed. Every resulting vector is a permutation of the given point, so it lies in $S$.
\end{proof}

We also tested actual constructions: the most popular level set in $\{0,\dots,d-1\}^k$, lifted to $\Z$, for $(d,k)\in\{(6,5),(8,5),(6,6),(10,5),(10,4),(12,4)\}$ and for the invariants $\sum x_i^2$, $\sum x_i^4$, $\sum x_i^6$, $(\sum x_i^2,\sum x_i^4)$ and $\sum2^{x_i}$. Every one of these sets contains a hexagon and a pentagon.

What remains is honest but narrow. A construction that beats $N^{2/3}$ for an elliptic pattern would have to use either invariants that are not symmetric in the digits, or symmetric invariants of unbounded degree for a pattern that is not contained in an orbit of a finite group. Norm graphs are of the first kind, since $V_q$ is not invariant under permuting coordinates. For five- or six-point elliptic patterns we know of no construction of either kind beating $N^{2/3}$.

\subsection{The twisted criterion}
For a rational shape $P$, let
\[
  \Lambda(P)=\Big\{\lambda\in\Q^E:\ \sum_r\lambda_r\,g(p_r)=0\ \text{for every polynomial $g$ of degree at most $2$}\Big\},
\]
the linear relations among the points of $P$ that are invisible to quadrics. To each $\lambda\in\Lambda(P)$ associate the cubic form $C_\lambda(x)=\sum_r\lambda_r\langle x,p_r\rangle^3$ on $\Q^m$. For the hexagon, $\lambda=\pm1$ on $\pm p$ gives $C_\lambda(x)=-6x_1x_2(x_1+x_2)$, which is the summed identity in the proof of \cref{thm:twisted}. The device of linear relations invisible to low-degree curves also drives the Cayley--Bacharach arguments of Pohoata~\cite{Poh} for grid-free graphs. There it is used for incidences of lines and curves; here it is used on the differences.

\begin{definition}
Let $q$ be a prime. A system $\Sigma$ with rational shape $P$ has a \emph{cubic witness at $q$} if there are $w_1,\dots,w_s\in\Z^m$ with the following properties.
\begin{itemize}
\item Every common zero in $\F_q^m$ of the forms $C_\lambda$, $\lambda\in\Lambda(P)$, reduced mod $q$, lies on one of the lines $\F_qw_i$.
\item Each $w_i$ takes at least three distinct values on $P$.
\end{itemize}
\end{definition}

If the common zeros of the $C_\lambda$ over $\overline\Q$ are finitely many rational lines, then this holds for all large $q$. If $\Lambda(P)=0$, there is no cubic witness, as for the pentagon.

\begin{theorem}[Twisted criterion]\label{thm:twist-crit}
Let $\cS$ be a finite family of integer systems. Let $q$ be a large prime such that every $\Sigma\in\cS$ satisfies the following.
\begin{itemize}
\item[(N)] $W_{P}(\F_q)$ contains no form of norm type.
\item[(B)] $\Sigma$ has a cubic witness at $q$, or $W_P(\Q)$ contains no sphere-compatible form.
\end{itemize}
Let $B\subseteq[1,q/K]$ be a Behrend sphere set for a suitable constant $K=K(\cS)$. Then $A(q,B)$ is $\cS$-free. If (N) and (B) hold for infinitely many primes $q$, then $\gamma(\cS)\ge3/4$. If moreover every colouring of every $F\in\cF$ has a witness in $\cS$, then $\ex(n,\cF)\ge n^{7/4}e^{-O(\sqrt{\log n})}$.
\end{theorem}

\begin{proof}
Write a solution in $A(q,B)$ as in \cref{lem:param}, with $c=(\gamma,\beta,t)$, $d_i=(\delta_i,e_i,\tau_i)$, $L(x)=\sum x_i\delta_i$, $\ell(x)=\sum x_ie_i$ and $\tau(x)=\sum x_i\tau_i$. Then $b_r=\beta+\ell(p_r)\in B$ and
\[
  t+\tau(p_r)=N\big(\gamma+L(p_r)\big)+\big(\beta+\ell(p_r)\big)^3 .
\]
Let $\lambda\in\Lambda(P)$, scaled to be integral and reduced mod $q$. Multiply by $\lambda_r$ and sum over $r$. The left side and $N(\gamma+L(p_r))$ are polynomials of degree at most $2$ in $p_r$, and so is $(\beta+\ell)^3-\ell^3$. Hence $C_\lambda(e)=\sum_r\lambda_r\ell(p_r)^3=0$, where $e=(e_1,\dots,e_m)$. Next we show that $e=0$.

\emph{Cubic witness.} Then $e=sw$ for some $w=w_i$ and $s\in\F_q$. Let $u_r=\langle w,p_r\rangle$ after clearing denominators, and choose rows with $u_1<u_2<u_3$. Then
\[
  (u_3-u_2)b_{r_1}+(u_2-u_1)b_{r_3}-(u_3-u_1)b_{r_2}\equiv0\pmod q .
\]
The left side is an integer of absolute value less than $q$ once $K>2(u_3-u_1)$, so it vanishes in $\Z$. Points of a sphere satisfy no non-trivial relation $\alpha x+\beta' z=(\alpha+\beta')y$ with $\alpha,\beta'>0$, by strict convexity, and the digit map preserves this. So $b_{r_1}=b_{r_2}=b_{r_3}$, hence $s(u_2-u_1)\equiv0$ and $s=0$.

\emph{Sphere case.} The integers $b_r\in[1,q/K]$ satisfy $\Sigma$ modulo $q$, hence in $\Z$ once $K\ge C$. By \cref{thm:sphere-crit}, applied to the same Behrend set, they are constant. So $\ell$ is constant on $P$ and $e=0$.

With $e=0$, the solution lies in the translate $V_q+(0,\beta,\beta^3)$. Translation preserves solutions, because rows sum to zero. So the solution is constant by (N) and \cref{thm:criterion}.

For the density statement, $|A(q,B)|=q^2|B|\ge q^{3}e^{-O(\sqrt{\log q})}$ in $\F_q^4$. \Cref{lem:base} with $d=1$ and \cref{lem:transfer} finish the proof, as in the proof of \cref{thm:ten}.
\end{proof}

For the hexagon, (N) holds for $q\equiv1\pmod 3$, and the witness lines are $x_1=0$, $x_2=0$ and $x_1+x_2=0$, each taking the three values $-1,0,1$. So \cref{thm:twist-crit} recovers \cref{thm:twisted}. Behrend's set is used here only through strict convexity, which is all that the progression-freeness in \cref{thm:twisted} was used for.

\subsection{Small configurations: what any freeness argument can give}\label{sec:small}
Call an edge of $F$ \emph{dangling} if it meets the union of the other edges in at most one vertex. A dangling edge lies on no cycle, so its difference occurs in no cycle identity.

\begin{lemma}\label{lem:twovalued}
Let $\Sigma$ be a system with zero row sums. If $\Sigma$ has a non-constant solution $x\in\{0,1\}^E$, then every set $A$ with at least two elements contains a non-constant solution, namely $a+(b-a)x$ for any $a\ne b$ in $A$. If $\Sigma$ has a non-constant solution in $\{0,1,2\}^E$, then every set containing a $3$-term progression contains a non-constant solution.
\end{lemma}

Two cases are automatic. If $F'$ has a dangling edge, the indicator of that edge is a two-valued solution of $\Sigma_{F',\kappa}$. If $F'$ has two edges, $\Sigma_{F',\kappa}$ is empty. Moreover, a solution of $\Sigma_{F,\kappa}$ restricts to a solution of $\Sigma_{F',\kappa|F'}$ for every $F'\subseteq F$, because the incidence equations of $F'$ are among those of $F$.

\begin{theorem}\label{thm:small}
Let $F$ be a tripartite, triangle-free linear $3$-graph with no dangling edge and at most $8$ edges.
\begin{enumerate}[label=(\alph*)]
\item If $F$ contains a wicket, then $\ex(n,F)=\Omega(n^{5/3})$. If $F$ contains the grid, then $\ex(n,F)\ge n^{7/4-o(1)}$. If $F$ contains $W^+$, then $\ex(n,F)=\Theta(n^2)$.
\item Suppose $F$ contains no wicket and is not one of the two configurations
\begin{align*}
  E_1&=\{012,034,056,178,1\,9\,10,3\,7\,11,4\,9\,12,5\,8\,12\},\\
  E_2&=\{012,034,056,178,2\,9\,10,3\,7\,11,4\,9\,12,5\,8\,12\}.
\end{align*}
Then $F$ has a class assignment $\kappa$ such that, for every connected $F'\subseteq F$ with at least two edges, $\Sigma_{F',\kappa|F'}$ has a non-constant solution in $\{0,1\}$. Consequently, for no set $A$ with $|A|\ge2$ does $(F,\kappa)$ have a witness in the sense of \cref{lem:transfer}.
\item For $F=E_1,E_2$ the same holds with $\{0,1,2\}$ in place of $\{0,1\}$. So no set containing a $3$-term progression yields a witness.
\end{enumerate}
\end{theorem}

\begin{proof}
(a) For every class assignment the wicket is a witness in $V_q$, by \cref{thm:normgraph}, and the grid is a witness in $A(q,B)$, by \cref{thm:twisted}. Now argue as in the proofs of \cref{thm:nine,thm:ten}. For $W^+$, the system $H_{[N],N}$ is an abelian subnet with $N^2$ edges, so it contains no $W^+$ by \cref{thm:nets}. Every graph without $W^+$ is free of $F$.

(b), (c) Up to isomorphism there are $1,2,7,19$ and $102$ triangle-free linear $3$-graphs with no dangling edge and $4,5,6,7,8$ edges. Of these, $3$ are not tripartite and $33$ contain a wicket. For each of the remaining $95$ configurations, the certificate file \texttt{obstructions.json} in the companion repository~\cite{code} records a class assignment $\kappa$ together with one of the following.
\begin{itemize}
\item For $88$ configurations: one vector $x\in\{0,1\}^E$ solving $\Sigma_{F,\kappa}$ that is non-constant on every connected $F'$ with at least three edges and no dangling edge.
\item For $5$ configurations: such a vector for each $F'$ separately.
\end{itemize}
By the remarks before the theorem, these vectors give (b) for all other $F'$. For $E_1$ and $E_2$, a search over $\{0,1,2\}^{E'}$ finds a class assignment for which every such $F'$ has a non-constant solution with values in $\{0,1,2\}$. Each certificate is checked by substituting into a handful of linear equations. The script \texttt{verify\_criteria.py} enumerates the configurations independently and checks every certificate. The consequences follow from \cref{lem:twovalued}.
\end{proof}

So, up to eight edges, a freeness argument with any set whatsoever proves a non-trivial lower bound for $F$ if and only if $F$ contains a wicket, apart from $E_1$ and $E_2$. For those two, any successful set must be free of progressions. Spheres and norm graphs also fail for them. For the class assignment of part~(c), every sub-configuration has either a two-valued solution or a space $W_P(\Q)$ containing an explicit positive definite form, hence a sphere-compatible one; and the norm criterion fails for $q\in\{7,13,19\}$. They are the smallest configurations whose status in the arithmetic model is open. Among the obstructed configurations are the loose cycles of length $4$, $5$ and $6$, for which $\ex_L(n,C_4),\ex_L(n,C_5)=\Theta(n^{3/2})$~\cite{EGM} and $\ex_L(n,C_6)=O(n^{4/3})$~\cite{CGJ}. Also included are the cube and Wagner duals (\cref{prop:cut}). So the exponents $5/3$ and $7/4$ are attached to the wicket and the grid, and are not artefacts of the cases treated in \cref{sec:proofs}.

\subsection{Why there is no theorem for a range of \texorpdfstring{$u$}{u}}
A statement $\ex_u(n)\ge n^{\alpha(u)-o(1)}$ beating deletion for a long range of $u$ cannot come from these constructions. The norm graph has rate $2/3$, and with a single twisted coordinate the rate is at most $(2+1)/4=3/4$. Meanwhile the deletion exponent $2-2/(u-5)$ reaches $7/4$ at $u=13$. There is also a structural reason. For a configuration with $v$ vertices and $e$ edges and a class system of full rank, the shape has dimension $m=v-e-2$. Then $W_P$ is cut out by $e$ conditions on a space of dimension $\binom{m+2}{2}$, so it is typically large unless $v\le e+O(\sqrt e)$. Large spaces of quadratic forms tend to contain forms of norm type (for planar shapes this is \cref{cor:conic}(c)), so in practice only dense configurations are certified, and for those deletion is already close to $n^2$.

\section{Limits of the method}\label{sec:limits}

\subsection*{Graphs of polynomial maps}
The norm graph is the graph of a quadratic map $\F_q^2\to\F_q$. No graph of a polynomial map of degree at most $3$ does better. That is why \cref{thm:twisted} restricts the domain to the non-algebraic set $\K\times B$: the twisted norm graph is the graph of a cubic map on that domain.

\begin{proposition}\label{prop:CW}
Let $q$ be odd, let $F\colon\F_q^D\to\F_q^s$ be a polynomial map of degree at most $3$, and suppose that $D>2s$. Then the graph $\{(x,F(x))\}\subseteq\F_q^{D+s}$ contains a non-trivial $3$-term progression, and hence a hexagon and a pentagon. Consequently every progression-free graph of such a map has size at most $|G|^{2/3}$, where $G=\F_q^{D+s}$ is the ambient group. The norm graph attains this bound.
\end{proposition}

\begin{proof}
Fix $x$ and put $\Delta(\delta)=F(x+\delta)+F(x-\delta)-2F(x)$. Each coordinate of $\Delta$ is a polynomial in $\delta$ with no constant term. Terms of odd degree in $\delta$ cancel. Since $F$ has degree at most $3$, the remaining terms have degree exactly $2$ in $\delta$. So $\Delta$ consists of $s$ polynomials of degree at most $2$ in $D>2s$ variables with the common zero $\delta=0$. By the Chevalley--Warning theorem~\cite{Chevalley,Warning}, they have a common zero $\delta\ne0$. Then $(x\pm\delta,F(x\pm\delta))$ and $(x,F(x))$ form a progression with common difference $(\delta,(F(x+\delta)-F(x-\delta))/2)\ne0$. For the size bound: if $D\le2s$, then $q^D\le q^{2(D+s)/3}$.
\end{proof}

For maps of degree $d$ the same argument gives the bound $2\lfloor d/2\rfloor/(2\lfloor d/2\rfloor+1)$. So beating $2/3$ with an algebraic graph needs degree at least $4$.

\subsection*{Spheres}
Behrend's construction takes lattice points on a sphere, and strict convexity excludes $3$-term progressions. Hexagons and pentagons are not excluded.

\begin{proposition}\label{prop:sphere}
Suppose that $c\pm d_0$, $c\pm d_1$, $c\pm d_2\in\R^k$, with $d_0+d_1+d_2=0$, lie on a sphere with centre $o$. Then $c-o\perp d_j$ for every $j$, and $|d_0|=|d_1|=|d_2|$. The same conclusion holds if only the pentagon $c\pm d_0$, $c\pm d_1$, $c+d_0+d_1$ lies on the sphere, and then $c-d_0-d_1$ lies on it as well.
\end{proposition}

\begin{proof}
From $|c+d-o|^2=|c-d-o|^2$ we get $(c-o)\cdot d=0$, and then $|d|^2=r^2-|c-o|^2$. In the pentagon case, $d_0,d_1\perp c-o$, and $|c+d_0+d_1-o|^2=|c-o|^2+|d_0+d_1|^2$ forces $|d_0+d_1|=|d_0|$.
\end{proof}

So spheres in $\R^k$ contain exactly the regular hexagons, and lattice spheres in dimension at least $3$ contain them. For example, on $|x|^2=2$ in $\Z^3$ one can take $c=0$, $d_0=(1,0,1)$, $d_1=(-1,1,0)$, $d_2=(0,-1,-1)$. The finite-field analogue of a regular hexagon is exactly an equilateral triangle for the norm, which is why the condition $q\equiv1\pmod 3$ appears.

\subsection*{Pentagons and twisting}

For pentagons the summed identity behind \cref{thm:twisted} has no analogue, and twisting provably does not help.

\begin{lemma}\label{lem:defect}
Let $q\equiv1\pmod 3$. For every $(\alpha,\beta)\in\F_q^2$ there are $\delta_0,\delta_1\in\K$ with
\[
  N(\delta_0)-N(\delta_1)=\alpha\qquad\text{and}\qquad N(\delta_0+\delta_1)-N(\delta_0)=\beta .
\]
\end{lemma}

\begin{proof}
The pairs $(\alpha,0)$ and $(\alpha,-\alpha)$ are attained with $\delta_1=0$ and with $\delta_0=0$ respectively, since $N$ maps $\K$ onto $\F_q$.

Otherwise we look for $\delta_0,\delta_1\ne0$. Put $s=N(\delta_1)$, $a=\alpha+s=N(\delta_0)$ and $w=\delta_0\bar\delta_1$. Then $N(w)=as$ and, by~\eqref{eq:polar}, $\Tr(w)=N(\delta_0+\delta_1)-N(\delta_0)-N(\delta_1)=\beta-s$. Conversely, given $s\notin\{0,-\alpha\}$ and $w\in\K$ with $N(w)=as$ and $\Tr(w)=\beta-s$, choose $\delta_1$ with $N(\delta_1)=s$ and put $\delta_0=w/\bar\delta_1$; this gives a solution. Such a $w$ exists if and only if $X^2-(\beta-s)X+as$ is irreducible over $\F_q$ or has a double root, that is, if and only if
\[
  f(s)=(\beta-s)^2-4(\alpha+s)s=-3s^2-(2\beta+4\alpha)s+\beta^2
\]
is a non-square or zero in $\F_q$.

Since $q\equiv1\pmod 3$, $-3$ is a non-zero square in $\F_q$. If $f$ has non-zero discriminant, then $\sum_s\chi(f(s))=-\chi(-3)=-1$ for the quadratic character $\chi$. So at least $(q+1)/2>2$ values of $s$ make $f(s)$ a non-square or zero, and one of them avoids $\{0,-\alpha\}$. If the discriminant $(2\beta+4\alpha)^2+12\beta^2$ vanishes, then $f$ has a double root $r=-(\beta+2\alpha)/3$, and $s=r$ works unless $r\in\{0,-\alpha\}$. In those cases $\beta=-2\alpha$ or $\beta=\alpha$, and the vanishing discriminant gives $48\alpha^2=0$, so $\alpha=\beta=0$, which is attained by $\delta_0=\delta_1=0$.
\end{proof}

\begin{proposition}\label{prop:pentagon-twist}
Let $q\equiv1\pmod3$, let $B\subseteq\F_q$, and let $g\colon B\to\F_q$ be any function. Then
\[
  A_g=\{(x,b,N(x)+g(b)):x\in\K,\ b\in B\}\subseteq\F_q^4
\]
contains a pentagon if and only if $B$ does. In particular, if $B$ has exponent $\theta=\log|B|/\log q$, then $A_g$ has exponent $(2+\theta)/4$, which exceeds $2/3$ only if $\theta>2/3$.
\end{proposition}

\begin{proof}
A pentagon in $A_g$ projects onto a pentagon or a single point in the $b$-coordinate. If the projection is a single point, then $g$ is constant on it, and the pentagon lies in a translate of $V_q$, which is impossible by \cref{thm:normgraph}.

Conversely, let $\beta\pm e_0$, $\beta\pm e_1$, $\beta+e_0+e_1$ be a pentagon in $B$, and write $g_j^\pm=g(\beta\pm e_j)$ and $g^*=g(\beta+e_0+e_1)$. Solving for $t$ and $\tau_j$ as in the proof of \cref{thm:normgraph} (with $\gamma=0$), the points
\[
  (\pm\delta_j,\ \beta\pm e_j,\ t\pm\tau_j)\ (j=0,1),\qquad(\delta_0+\delta_1,\ \beta+e_0+e_1,\ t+\tau_0+\tau_1)
\]
lie in $A_g$ for suitable $t,\tau_j$ if and only if
\[
  N(\delta_0)-N(\delta_1)=\tfrac12\big(g_1^++g_1^--g_0^+-g_0^-\big)\quad\text{and}\quad
  N(\delta_0+\delta_1)-N(\delta_0)=g_0^++\tfrac12\big(g_1^+-g_1^-\big)-g^* .
\]
By \cref{lem:defect} such $\delta_0,\delta_1$ exist. The resulting pentagon in $A_g$ is non-constant because its $b$-coordinates are.
\end{proof}

\subsection*{The case \texorpdfstring{$u=12$}{u=12}}

\begin{proposition}\label{prop:twelve}
Let $A\subseteq[N]$ be hexagon-free. Every set of eight edges of $H_{A,N}$ spanning at most twelve vertices is $2$-regular on exactly $12$ vertices. It is the dual of the cube $Q_3$ or of the Wagner graph $M_8$: its edges correspond to the vertices of the graph, and its vertices to the edges of the graph.
\end{proposition}

\begin{proof}
Let $F$ be such a configuration.
\begin{itemize}
\item If $F$ has a pendant edge, removing it leaves seven edges on at most eleven vertices, which is impossible by \cref{thm:reduction}.
\item Otherwise all degrees are at least $2$, so $|V(F)|\le12$. If $|V(F)|\le11$, removing any edge again leaves seven edges on at most eleven vertices.
\end{itemize}
So $F$ is $2$-regular on $12$ vertices, and it is the dual of a cubic multigraph $\Gamma$ on $8$ vertices. Linearity makes $\Gamma$ simple. Triangles of $F$ correspond to triangles of $\Gamma$, and $F$ is triangle-free. Among the six cubic graphs on $8$ vertices, the triangle-free ones are exactly $Q_3$ and $M_8$.
\end{proof}

The deletion bound for $u=12$ is $n^{12/7}$, and $7/4>12/7$. So it would suffice to have a hexagon-free set of exponent above $5/7$ whose triple system contains no copy of $Q_3^*$ or $M_8^*$. The freeness method of this paper cannot provide one, for any set.

\begin{proposition}\label{prop:cut}
Let $\Gamma$ be a cubic graph and $F=\Gamma^*$ its dual. A class assignment $\kappa$ of $F$ is a proper $3$-edge-colouring of $\Gamma$. Suppose that one colour class of $\kappa$ is an edge cut $\delta(X)$ of $\Gamma$, with $\emptyset\ne X\ne V(\Gamma)$. Then for all $a\ne b$, the tuple $s_x=a+(b-a)\mathbf 1_X(x)$ is a non-constant solution of $\Sigma_{F,\kappa}$. So no set with two elements is $\Sigma_{F,\kappa}$-free.

For $\Gamma=Q_3$ and $\Gamma=M_8$, every class system $\Sigma_{F,\kappa}$ has a non-constant solution with values in $\{a,b\}$.
\end{proposition}

\begin{proof}
Let $k$ be the colour of the cut, and put $u_x=-k(b-a)\mathbf 1_X(x)$. Each vertex of $F$ is an edge $xy$ of $\Gamma$ with some colour $c$, and gives the equation $u_x+cs_x=u_y+cs_y$. If $x$ and $y$ are on the same side of the cut, both sides agree. Otherwise $c=k$, and both sides equal $ka$. Eliminating the $u_x$ shows that $(s_x)$ solves $\Sigma_{F,\kappa}$.

The second statement is a direct check of the $24$ class systems of $Q_3^*$ and the $18$ of $M_8^*$, performed by the script \texttt{verify\_criteria.py}. For the three parallel classes of the cube it is the cut solution above.
\end{proof}

So for $u=12$, \cref{lem:base,lem:transfer} are powerless. Precisely, the obstruction applies to every arithmetic triple system $H_{A,N}$ or $H_A$, for every difference set $A$ in $\Z$ or in an abelian group, whenever $(12,8)$-freeness is to be certified through \cref{lem:transfer}. It does not apply to arguments that control genuine copies directly, nor to constructions that are not arithmetic triple systems. We make no claim about those. What \emph{is} intrinsic to all arithmetic triple systems, with no assumption on the method, is \cref{lem:APforce}: a $(12,8)$-free arithmetic triple system has a progression-free difference set, so over $\F_p^n$ it has at most $3|V|^{1+\lambda_p}$ edges (\cref{thm:ffmodel}). Any construction must control the \emph{non-degenerate} solutions directly, and the digit lift does not preserve non-degeneracy. Computation shows the norm graph itself fails at this level. In the integer lift of $V_7$ (\cref{lem:base} with $d=1$), the system $H_{Z,N}$ contains genuine copies of $Q_3^*$. It contains no copy of $M_8^*$, and neither do the nets of $V_7$ and $V_{13}$ over $\F_q^3$, which do contain $Q_3^*$. Every $A(q,B)$ contains translates of $V_q$. So the cube dual is the real obstruction for norm-type constructions at $u=12$.

\section{Exponents of systems, seeds and computations}\label{sec:framework}

For a finite family $\cS$ of systems, let $r_\cS(N)$ be the largest size of an $\cS$-free subset of $[N]$.

\begin{proposition}\label{prop:exponent}
The limit
\[
  \gamma(\cS)=\lim_{N\to\infty}\frac{\log r_\cS(N)}{\log N}
\]
exists and equals $\sup\log|X|/\log|G|$, taken over all groups $G=\Z_m^k$ and all $\cS$-free $X\subseteq G$.
\end{proposition}

\begin{proof}
\Cref{lem:base} with $d\to\infty$ gives $\liminf\ge\sup$. Conversely, an $\cS$-free $A\subseteq[N]$ is $\cS$-free in $\Z_{CN+1}$. Indeed, for $y_i\in A$ we have $|\sum a_iy_i|=|\sum a_i(y_i-1)|\le C(N-1)$, so a solution modulo $CN+1$ is a solution in $\Z$. This gives $\limsup\le\sup$.
\end{proof}

Thus \cref{thm:normgraph,thm:twisted} say $\gamma(\{\Sigma_1,\Sigma_2,\Pi\})\ge2/3$ and $\gamma(\cG)\ge3/4$, and \cref{conj:GL} for $u=9$ (respectively $u\in\{10,11\}$) implies $\gamma<1$ for these families.

\subsection*{Seeds}
Hametner and Solymosi~\cite{HS} lift sets $A\subseteq\Z_m$ that are not free but carry an integer \emph{certificate}, building on~\cite{CFTZ}. By Farkas' lemma such a certificate exists if and only if no non-zero measure on the non-constant solutions in $A^s$ has equal marginals.

If the solution set of a system is invariant under a group of variable permutations acting transitively, the orbit of any non-constant solution supports such a measure, so certificates cannot exist. This applies to the hexagon system, which is invariant under permutations of $(d_0,d_1,d_2)$ and under $d\mapsto-d$. Certificates therefore cannot improve \cref{thm:twisted}. For the wicket systems certificates do help in small cyclic groups. A computer search finds a $12$-element seed in $\Z_{65}$ with an explicit integer certificate, while exhaustive search shows that progression- and pentagon-free subsets of $\Z_{65}$ have at most $8$ elements. Even so, they reach only the rate $\log12/\log65\approx0.595<2/3$.

\subsection*{Computations}
Computer searches show how far the algebraic constructions are from what local search finds.
\begin{itemize}
\item In cyclic groups $\Z_m$ with $m$ up to a few hundred, exhaustive and local searches for hexagon-free sets reach rates of only about $0.61$. The best is a $16$-element set in $\Z_{91}$ (rate $0.6146$), which is optimal there by exhaustive search. In $\F_{13}^2$ local search reaches $25$ points (rate $0.627$).
\item Restricting to unions of cosets of multiplicative subgroups of $\Z_p$ does no better.
\item In $\F_7^3$, local search from scratch finds hexagon-free sets of size only $34$, while $V_7$ has $49$ points and admits no hexagon-free extension by a single point.
\end{itemize}
The algebraic constructions are therefore not within reach of naive search, and conversely the searches suggest no better construction in small groups. All these checks, and the computation quoted in \cref{sec:limits} about the case $u=12$, are sanity checks only. The companion code~\cite{code} also verifies \cref{thm:normgraph,thm:twisted} by brute force for $q\in\{5,7,11,13\}$.

\section{Open problems}\label{sec:open}

\begin{problem}
Determine $\gamma(\cG)$, the exponent of the largest hexagon-free subsets of $[N]$, now known to satisfy $3/4\le\gamma(\cG)\le1$. If $\gamma(\cG)=1$, \cref{conj:GL} fails for $u=10$ and $u=11$. F\"uredi and Ruszink\'o suggested $r(n,A_6)$ might be $n^{1-o(1)}$~\cite{FR}. By \cref{cor:nets}, the same question for abelian subnets is the F\"uredi--Ruszink\'o problem.
\end{problem}

\begin{problem}
Is there a pentagon-free set with exponent larger than $2/3$? Equivalently, can $\ex_9(n)\ge n^{5/3+\eps}$ be achieved by arithmetic triple systems? By \cref{prop:CW}, such a set cannot be the graph of a quadratic map, and by \cref{prop:pentagon-twist} no twist of the norm graph by a function of a further coordinate helps. For the wicket itself only $n^{5/3}\le\ex_L(n,W)=o(n^2)$ is known~\cite{Sol}.
\end{problem}

\begin{problem}
Find sets $B\subseteq\F_q^k$ with $k\ge2$ and cubic maps $g$ such that $\{(x,b,N(x)+g(b))\}$ is hexagon-free with rate above $3/4$. In the proof of \cref{thm:twist-crit} the cubic identity then cuts out a hypersurface rather than finitely many lines, and $B$ must avoid the hexagon patterns on it.
\end{problem}

\begin{problem}
Do arithmetic triple systems beat deletion for $u=12$? By \cref{prop:cut}, this needs a lifting argument for non-degenerate solutions, together with a hexagon-free set of exponent above $5/7$ whose triple system avoids genuine copies of $Q_3^*$ and $M_8^*$.
\end{problem}

\begin{problem}
Determine $\ex_L(n;T,G)$ for subgraphs of $3$-nets of non-abelian groups, where $W^+$ can occur (\cref{sec:nets}).
\end{problem}

\begin{problem}
Prove any power-saving upper bound for pentagon-free or hexagon-free subsets of $[N]$. By \cref{cor:GLimplies}, this is implied by \cref{conj:GL} for $u=9$ (respectively $u=10$ or $11$).
\end{problem}

\begin{corollary}\label{cor:GLimplies}
If \cref{conj:GL} holds for $u=9$ with exponent $\eps$, then every $\{\Sigma_1,\Sigma_2,\Pi\}$-free $A\subseteq[N]$ has $|A|=O(N^{1-\eps})$. If it holds for $u=10$ or $u=11$ with exponent $\eps$, then every hexagon-free $A\subseteq[N]$ has $|A|=O(N^{1-\eps})$.
\end{corollary}

\begin{proof}
$H_{A,N}$ has $N|A|$ edges and at most $6N$ vertices; apply \cref{thm:transfer95,thm:reduction}.
\end{proof}

Finally, the norm graph is not a seed for Ruzsa's single equation $x+3y=2z+2w$; for $q=7$ the certificate linear program is infeasible. So these methods do not bear directly on Green's Problem~16~\cite{Green}.

\subsection*{Code and data availability}
All code and certificates are in the public repository~\cite{code}
\begin{center}\url{https://github.com/vihaanvajpeyi/gowers-long-norm-graphs}\end{center}
released under the MIT licence; the version used for this paper is tagged \texttt{v1.0}. It contains:
\begin{itemize}
\item \texttt{verify\_constructions.py}, which checks \cref{thm:normgraph,thm:twisted} by brute force for small $q$, confirms the predicted failures for $q\equiv2\pmod 3$ and for sets $B$ containing a progression, and checks \cref{lem:defect,prop:pentagon-twist} in small cases. None of the proofs depends on it.
\item \texttt{verify\_criteria.py}, which checks \cref{thm:criterion} against brute force on all class systems of configurations with at most $6$ edges and at most $e+4$ vertices; the hexagon cubic witness and the line property of \cref{thm:twist-crit} in $A(7,\F_7)$; the second statement of \cref{prop:cut}; \cref{ex:F8,lem:APforce}; the examples of \cref{thm:symmetric}; and the exceptional configurations $E_1,E_2$.
\item \texttt{certificates/obstructions.json}, the certificates for \cref{thm:small}(b): a class assignment and a $\{0,1\}$-vector for each of the $93$ configurations. \texttt{verify\_criteria.py} re-enumerates the configurations independently and checks every certificate by substitution.
\end{itemize}
Only \cref{thm:small}(b),(c), the second statement of \cref{prop:cut} and \cref{ex:F8} depend on the second script and the certificate file. Each script runs in under a minute with Python~3, \texttt{numpy}, \texttt{sympy} and \texttt{networkx}.

\end{document}